\documentclass[11pt]{amsart}
\usepackage{graphicx}
\usepackage{amssymb}
\usepackage{xcolor}
\usepackage{hyperref}
\hypersetup{
    colorlinks=true,
    linkcolor=black,
    filecolor=magenta,
    urlcolor=blue,
}
\theoremstyle{plain}
\newtheorem{theorem}{Theorem}[section]
\newtheorem{lemma}[theorem]{Lemma}
\newtheorem{proposition}[theorem]{Proposition}
\newtheorem{corollary}[theorem]{Corollary}

\newtheorem{question}[theorem]{Question}
\newtheorem{maintheorem}{Theorem}

\theoremstyle{definition}

\newtheorem{example}[theorem]{Example}
\theoremstyle{remark}
\newtheorem{remark}[theorem]{Remark}

\numberwithin{equation}{section}
\newcommand{\sh}{\operatorname{sh}}
\newcommand{\supp}{\operatorname{supp}}
\newcommand{\Span}{\operatorname{span}}

\title{Toeplitz and Hankel products on generalised Fock spaces}
\author{Jaroslav Brad\'ik}
\address{Mathematical Institute, Silesian University in Opava, Na Rybn\'i\v{c}ku 1, 74601, Opava, Czech Republic}
\email{jaroslav.bradik@math.slu.cz}
\thanks{Research supported by GA\v{C}R grant no.~25-18042S}

\begin{document}

\begin{abstract}
Yan and Zheng characterised the bounded Toeplitz products $T_fT_g$ and Hankel
products $H_f^*H_g$ on the Fock space of $\mathbb{C}$ for polynomial symbols $f,g$ in $z$
and $\bar z$. We study the same problem on the
generalised Fock spaces $A^2(\mu_m)$, $m>0$, of entire functions on
$\mathbb{C}^n$ square integrable with respect to $e^{-|z|^m}dV(z)$,
considered by Bommier-Hato and Youssfi. We show that, for all $m>0$ and
$n\ge1$, $T_fT_g$ is bounded only if $f$ or $g$ is zero or both are
constants. For Hankel products we follow an idea of Bommier-Hato and Youssfi
and also study the operator $H_{fg}^*H_{fg}$, $H_{fg}=H_f^*H_g$, which is
positive on polynomials and gives access to Schatten classes. Let $D$ be the
sum of the total degrees of the anti-holomorphic parts of $f$ and $g$. Then
$H_f^*H_g$ is bounded if $D\le m$, compact if $D<m$, and in the Schatten
class $S_p$ if $p(1-D/m)>n$. These conditions are also necessary whenever a
certain leading symbol of $(f,g)$ does not vanish identically, which for given
$f$ and $g$ can fail only if $n\ge2$, and then for at most one value of $m$,
which is rational and at least $2$; for $n\ge2$ and every integer $m\ge2$
they are not necessary in general. For $m=2$, $H_f^*H_g$ is a Toeplitz
operator with an explicit polynomial symbol, and for monomials times integer
powers of $|z|^2$ a composition formula valid for all $m$ gives a complete
answer. We also clarify results of Zhang, Cao and He on Hankel
products on Fock--Sobolev spaces.
\end{abstract}


\maketitle

\section{Introduction}\label{sec:intro}

For $\alpha>0$ let $F^2_\alpha$ be the Fock space of entire functions on
$\mathbb{C}$ that are square integrable with respect to
$\frac{\alpha}{\pi}e^{-\alpha|z|^2}dA(z)$. Sarason's problem asks for which
symbols $f$ and $g$ the product $T_fT_g$ of Toeplitz operators is bounded. In
its original form, with $f$ holomorphic and $g$ anti-holomorphic, it was solved
by Cho, Park and Zhu \cite{Cho2014} on the Fock spaces $F^2_\alpha$ of
$\mathbb{C}^n$, and by Bommier-Hato,
Youssfi and Zhu \cite{Hato2017} on the Fock spaces of $\mathbb{C}$ with
weights $e^{-|z|^m}$, $m\ge2$; see
Remark~\ref{rem:sarason} for the relation to our results. In
\cite{Yan2020}, Yan and Zheng studied this problem, together with the
analogous problem for Hankel products $H_f^*H_g$, for symbols in the class
$\mathcal{S}$ of polynomials in $z$ and $\bar z$. They proved:
\begin{enumerate}
\item for non-zero $f$ and $g$, $T_fT_g$ is bounded if and only if $f$ and
$g$ are constants \cite[Theorem~1.1]{Yan2020};
\item $H_f^*H_g$ is bounded if and only if $f$ is holomorphic, or $g$ is
holomorphic, or $f=f_1+a\bar z$ and $g=g_1+b\bar z$ with holomorphic
polynomials $f_1,g_1$ and constants $a,b$ \cite[Theorem~1.2]{Yan2020}.
\end{enumerate}
Their main tools are the quasi-homogeneous expansion of the symbols with
weight $(1,-1)$, which splits $f$ into the pieces $F_k$ of terms
$z^i\bar z^j$ with $i-j=k$ \cite[Section~2]{Yan2020}, and the action of
$T_{z^i\bar z^j}$ on the standard orthonormal basis \cite[Lemma~2.1]{Yan2020},
under which each piece acts as a weighted shift; the growth of the weights is
obtained from Stirling's formula.

Hankel products are harder to characterise than Toeplitz products. For entire
functions $f$ and $g$, Ma, Yan, Zheng and Zhu \cite{Ma2019} studied when the
Hankel product with the anti-holomorphic symbols $\bar f$ and $\bar g$ is
bounded or compact on $F^2_\alpha$, as a companion to Sarason's problem. They
show that the condition suggested by the Toeplitz case, boundedness of
$\|H_{\bar f}k_z\|\,\|H_{\bar g}k_z\|$ for the normalised reproducing kernels
$k_z$, is sufficient but not necessary \cite[Theorem~B]{Ma2019}, and they
settle several special classes of symbols; the general problem remains open.
Toeplitz and Hankel
products with polynomial symbols on $\mathbb{C}^n$ were studied by Zhang, Cao
and He \cite{Zhang2022} on the Fock--Sobolev spaces, for symbols that are
products of polynomials in one variable each; see Section~\ref{sec:m2}. Their
characterisation of bounded Hankel products does not hold for $n\ge2$; see
Remark~\ref{rem:ZCH}.

Bommier-Hato and Youssfi \cite{Hato2007} considered the generalised Fock
spaces $A^2(\mu_m)$ of entire functions on $\mathbb{C}^n$ that are square
integrable with respect to $d\mu_m(z)=e^{-|z|^m}\,dV(z)$, $m>0$,
and
characterised the bounded, compact and Schatten class Hankel operators
$H_{\bar f}$ with anti-holomorphic symbols. In particular, $H_{\bar f}$ is
bounded if and only if $f$ is a polynomial of degree at most $m/2$
\cite[Theorem~A]{Hato2007}.

The aim of this paper is to generalise the results of \cite{Yan2020} to the
spaces $A^2(\mu_m)$ on $\mathbb{C}^n$. The starting point is the following
observation: \cite[Lemma~2.4]{Hato2007} is a generalised version of
\cite[Lemma~2.1]{Yan2020}, where the parameter $\alpha$ is ignored by setting
$\alpha=1$, and it can be used to generalise the results of \cite{Yan2020} to a
wider family of Fock spaces. In the orthonormal basis of normalised monomials,
$T_{z^p\bar z^q}$ acts as a weighted shift whose weight is the product of the
Gaussian weight of the case $m=2$, which does not depend on $m$, and a radial
factor that depends only on the degree and carries all the dependence on $m$
(Lemma~\ref{lem:weights}). Unfortunately, there is a misprint in
\cite[Lemma~2.4]{Hato2007}, so we restate it in Lemma~\ref{lem:BHY}.

Let $\mathcal{P}$ denote the holomorphic polynomials on $\mathbb{C}^n$. For
$f\in\mathcal{S}$ we write $f=f_h+f_a$, where $f_h$ is the pure holomorphic
part of $f$, and $\deg$ denotes the total degree in $z$ and $\bar z$; for
these notions, the multi-index notation and the Wirtinger derivatives
$\partial_{\bar z}^\gamma$ see Section~\ref{sec:prelim}. Our main results are
the following.

\begin{maintheorem}[Theorem~\ref{thm:toeplitz}]\label{main:toeplitz}
Let $m>0$, $n\ge1$ and $f,g\in\mathcal{S}$. Then $T_fT_g$ is bounded on
$A^2(\mu_m)$ if and only if $f=0$, or $g=0$, or $f$ and $g$ are constants.
\end{maintheorem}

\begin{maintheorem}[Theorem~\ref{thm:hankel}]\label{main:hankel}
Let $m>0$, $n\ge1$ and $f,g\in\mathcal{S}$. If $f$ or $g$ is holomorphic,
then $H_f^*H_g=0$. Otherwise, put $D=\deg f_a+\deg g_a$. Then:
\begin{enumerate}
\item if $D\le m$, then $H_f^*H_g$ is bounded on $A^2(\mu_m)$;
\item if $D<m$, then $H_f^*H_g$ is compact;
\item if $p>0$ and $p\big(1-\frac Dm\big)>n$, then $H_f^*H_g\in S_p$;
\item if $n=1$ or $g=f$, the converses of (1)--(3) hold. In general, for
given $f$ and $g$, they hold for all $m>0$ with at most one exception, which
is a rational number $m\ge2$; in particular, they hold if $0<m<2$ or $m$ is
irrational.
\end{enumerate}
\end{maintheorem}

In particular (Corollary~\ref{cor:single}), for $f\in\mathcal{S}$ with
$f_a\neq0$ the Hankel operator $H_f$ is bounded if and only if
$\deg f_a\le\frac m2$, compact if and only if $\deg f_a<\frac m2$, and in $S_p$
if and only if $p>2n$ and $\deg f_a<\frac{m(p-2n)}{2p}$. For anti-holomorphic
symbols $f=\bar h$, $h\in\mathcal{P}$, this is \cite[Theorems~A
and~B]{Hato2007}; Corollary~\ref{cor:single} extends them to all symbols in
$\mathcal{S}$.

\begin{maintheorem}[Theorem~\ref{thm:hankelCn}]\label{main:hankelCn}
Let $m=2$, $n\ge1$ and $f,g\in\mathcal{S}$. Then $H_f^*H_g=T_{\Phi(f,g)}$,
where
\[
\Phi(f,g)=\sum_{\gamma\in\mathbb{N}_0^n\setminus\{0\}}\frac{(-1)^{|\gamma|+1}}{\gamma!}\,
\overline{\partial_{\bar z}^\gamma f}\;\partial_{\bar z}^\gamma g ;
\]
the sum is finite, since $\partial_{\bar z}^\gamma f=0$ for $|\gamma|>\deg f$.
Consequently, $H_f^*H_g$ is bounded if and only if $\Phi(f,g)$ is a constant
$c$, in which case $H_f^*H_g=c\,I$; and $H_f^*H_g$ is compact, or belongs to
some Schatten class $S_p$, if and only if $\Phi(f,g)=0$.
\end{maintheorem}

For $m=2$ and $n=1$, Theorem~\ref{main:toeplitz} for non-zero symbols and
Theorem~\ref{main:hankel} reduce to \cite[Theorems~1.1 and~1.2]{Yan2020}
(Remark~\ref{rem:n1}(2) and Corollary~\ref{cor:YZ}).
Theorem~\ref{main:hankel} shows that the sufficient condition $D\le m$ becomes
weaker as $m$ grows; for $n=1$, where it is also necessary, the class of
admissible symbols grows with $m$. For $n\ge2$ this monotonicity can fail at the
exceptional value of $m$: for $f=|z|^2\bar z_1^2$ and $g=\bar z_2$,
$H_f^*H_g$ is compact for $m=3$ but unbounded for $3<m<5$
(Example~\ref{ex:radmono}(1)). For $0<m<2$ the class of admissible symbols
consists only of the pairs in which $f$ or $g$ is holomorphic: otherwise $D\ge2>m$, and $H_f^*H_g$ is unbounded, because the
conditions of Theorem~\ref{main:hankel} are necessary for $0<m<2$. Thus, as
for Toeplitz products, only trivial products are bounded; here they are zero.
For $m=2$ the
bounded ones are described by Theorem~\ref{main:hankelCn}, and for $m>2$ there
are non-zero compact Hankel products. The necessity part of Theorem~\ref{main:hankel} holds whenever
the leading symbol $\sigma_m(F,G)$ of Section~\ref{sec:leading} does not
vanish identically, where $F$ and $G$ are the top-degree parts of $f_a$ and
$g_a$. For $n=1$ it never vanishes identically
(Lemma~\ref{lem:sigmanonzero}(2)). For $n\ge2$ and given $F$ and $G$, it
vanishes identically for at most one value of $m$; this value is rational, at
least $2$, and given explicitly in terms of $F$ and $G$
(Proposition~\ref{prop:sigmavanish} and Corollary~\ref{cor:sigmanonzero}).
For $m=2$,
Theorem~\ref{main:hankelCn} exhibits cancellations without a one-dimensional
counterpart; for instance $H_{\bar z_1}^*H_{\bar z_2}=0$ on $A^2(\mu_2)$
(Example~\ref{ex:Cn}). For general $m$, we write $T_{z^p\bar z^q}=S^{*q}S^p$
with $S_j=M_{z_j}$ and the adjoints $S_j^*=T_{\bar z_j}$. Then $H_f^*H_g$ is
given by commutators $[S^{*d},S^b]$, which split into a Gaussian part and a
radial part whose coefficients are ratios of Gamma functions of the Euler
operator (Proposition~\ref{prop:antiwick}).

For $f=|z|^{2r}z^a\bar z^b$ and $g=|z|^{2t}z^c\bar z^d$ with
$r,t\in\mathbb{N}_0$, the composition formula gives, together with
Theorem~\ref{main:hankel}, a complete answer (Theorem~\ref{thm:radmono}):
either $H_f^*H_g=0$, or the conditions of Theorem~\ref{main:hankel}, with $D$
replaced by $D-(j-1)m$, are necessary and sufficient, where $j\in\{1,2,3\}$ is
given explicitly in terms of $m$, $r$, $t$, $|b|$ and $|d|$, and $j\ge2$
exactly when $\sigma_m(F,G)\equiv0$ (here $F=f$ and $G=g$).
Theorem~\ref{thm:radmono} also allows real $r,t\ge0$ when $b\cdot d=0$; then
$f$ and $g$ need not lie in $\mathcal{S}$, $H_f^*H_g$ is defined as in
Section~\ref{sec:radial}, and the same conclusion holds with
$D=2r+2t+|a|+|b|+|c|+|d|$. For instance, for $f_k=(|z|^{m-2}\bar z_1)^k$ and
$m>2$, $H_{f_k}^*H_{\bar z_2}$ vanishes for $k=1$, as also follows by
integration by parts (Lemma~\ref{lem:ibp}), is compact and non-zero for
$k=2$, and is unbounded for $k\ge3$; for $k=2$ it is $M_{z_1^2}\partial_2$
composed with a fractional integral of order $1+\frac2m$ in the radial
variable (Corollary~\ref{cor:family}). For every integer $m\ge3$ we have
$f_2\in\mathcal{S}$ and $D=2m-1>m$. Thus, for $n\ge2$ and every integer
$m\ge2$, the conditions of Theorem~\ref{main:hankel} are not necessary in
general. For rational $m>2$, the exceptional pairs in which $F$ or $G$ has
several monomials, or $f_a$ or $g_a$ has lower-degree parts, remain open
(Question~\ref{q:products}). In \cite{Ma2019} the symbols are $\bar f$ and
$\bar g$ with $f,g\in F^2_\alpha$. For polynomial $f$ and $g$ they settle the
problem themselves \cite[Theorems~19 and~20]{Ma2019}, in agreement with
\cite{Yan2020} and Theorem~\ref{main:hankel}, so the difficulty there comes
from transcendental entire functions, which allow cancellations without a
polynomial counterpart; for instance, $H_{\bar f}^*H_{\bar g}=0$ for
$f(z)=e^{2\alpha\pi iz}$ and $g(z)=e^z$ \cite[Corollary~11]{Ma2019}. For
polynomial symbols, one variable is completely settled by
Theorem~\ref{main:hankel}, and for $n\ge2$ the difficulty appears only for
rational $m\ge2$, through cancellations between different variables.

Our treatment of Hankel products rests on two observations. First, in the
orthonormal basis $e_\alpha=z^\alpha/\|z^\alpha\|$ of normalised monomials,
the operator $H_{fg}=H_f^*H_g$ has only finitely many non-zero diagonals, that
is, $H_{fg}e_\alpha=\sum_{s\in\Sigma}c_s(\alpha)\,e_{\alpha+s}$ for a finite
set $\Sigma\subset\mathbb{Z}^n$ (Section~\ref{sec:Hframework}). We call these diagonals the \emph{bands} of
$H_{fg}$ and the numbers $c_s(\alpha)$ its \emph{band coefficients}. Second,
following the idea used by Bommier-Hato and Youssfi in the proof of
\cite[Theorem~4.2]{Hato2007}, together with $H_{fg}$ we consider the
operator $H=H_{fg}^*H_{fg}$, whose diagonal entries are the sums of the squares
of the band coefficients. By Lemma~\ref{lem:Hoperator}, $H_{fg}$ is bounded or compact if and
only if $H$ is, and for a single band $H$ is diagonal and
its eigenvalues are the squares of the singular values of $H_{fg}$, which gives
access to Schatten classes. For several bands, Schatten classes are handled by
an averaging argument (Lemma~\ref{lem:schattenbands}) taken from
\cite[Lemmas~5.4 and~5.5]{Hato2007}. For monomial symbols the band
coefficients are given by an exact formula (Lemma~\ref{lem:deltaexact}), which
yields a uniform upper bound and the leading asymptotics.

\subsection*{Organisation}
Section~\ref{sec:prelim} collects notation, the key lemma (a corrected
restatement of \cite[Lemma~2.4]{Hato2007}), the definitions of the operators,
and the weights of monomial Toeplitz operators used throughout.
Section~\ref{sec:toeplitz} proves Theorem~\ref{main:toeplitz}, and
Section~\ref{sec:toeplitzspecial} compares it with known results.
Section~\ref{sec:hankel} derives a composition formula for Hankel products
that holds for all $m$, proves Theorem~\ref{main:hankel}, and obtains
Theorem~\ref{main:hankelCn} as the case $m=2$ of the composition formula.
Section~\ref{sec:hankelspecial} compares these results with \cite{Yan2020}
and \cite{Hato2007} and discusses the Gaussian weight in several variables.
Section~\ref{sec:phi} discusses the symbol $\Phi$ of
Theorem~\ref{main:hankelCn} and its analogue for general $m$, in particular
the pairs with vanishing leading symbol for rational $m>2$, and ends with open
questions, including one on Fock--Sobolev spaces.

\section{Preliminaries}\label{sec:prelim}

\subsection{Notation}

For multi-indices $\alpha,\beta,q\in\mathbb{N}_0^n$ we write
$|\alpha|=\alpha_1+\dots+\alpha_n$, $\alpha!=\alpha_1!\cdots\alpha_n!$,
$\binom{\alpha}{\beta}=\prod_j\binom{\alpha_j}{\beta_j}$, and $\beta\le\alpha$
if $\beta_j\le\alpha_j$ for all $j$. We use $z^\alpha=z_1^{\alpha_1}\cdots
z_n^{\alpha_n}$ and $\partial^q=\partial_1^{q_1}\cdots\partial_n^{q_n}$, where
$\partial_j=\partial/\partial z_j$, and $\mathbf 1_j\in\mathbb{N}_0^n$ is the $j$-th unit vector.
For $x,y\in\mathbb{R}^n$, $x\cdot y=\sum_jx_jy_j$ denotes the Euclidean scalar
product.

Let $\mathcal{P}$ denote the holomorphic polynomials on $\mathbb{C}^n$, and
let $\mathcal{S}$ be the set of polynomials in $z$ and $\bar z$, that is,
finite sums
\[
f(z)=\sum_{a,b\in\mathbb{N}_0^n}c_{a,b}\,z^a\bar z^b,\qquad c_{a,b}\in\mathbb{C};
\]
equivalently, $\mathcal{S}$ consists of the polynomials with complex
coefficients in $\operatorname{Re}z_j$ and $\operatorname{Im}z_j$,
$j=1,\dots,n$. Since $z_1,\dots,z_n,\bar z_1,\dots,\bar z_n$ are
algebraically independent as functions on $\mathbb{C}^n$, the coefficients
$c_{a,b}$ are determined by $f$. For $h\in\mathcal{S}$ we
write $\partial_z^\gamma h$ and $\partial_{\bar z}^\gamma h$ for the Wirtinger
derivatives, that is, the derivatives of $h$ as a polynomial in the
independent variables $z$ and $\bar z$; note that
$\partial_z^\gamma\bar h=\overline{\partial_{\bar z}^\gamma h}$. By $\deg h$
we denote the total degree of $h$, so that $\deg(z^a\bar z^b)=|a|+|b|$. For a
monomial $w=z^a\bar z^b$ we put
\[
\sh(w)=a-b\in\mathbb{Z}^n,\qquad t_w=a+b\in\mathbb{N}_0^n ;
\]
the shift $\sh(w)$ and the vector $t_w$ determine $w$.

For $f=\sum_{a,b}c_{a,b}z^a\bar z^b\in\mathcal{S}$ and $k\in\mathbb{Z}^n$ let
$F_k$ be the sum of the terms $c_{a,b}z^a\bar z^b$ with $a-b=k$, i.e.\ of the
terms of shift $k$. This gives the (finite) \emph{quasi-homogeneous
decomposition}
\[
f=\sum_{k\in\mathbb{Z}^n}F_k ,
\]
which for $n=1$ is the quasi-homogeneous expansion with weight $(1,-1)$ used in
\cite{Yan2020}. Equivalently, $F_k$ is the component of $f$ on which the torus
acts by the character $e^{ik\cdot\vartheta}$:
\[
F_k(e^{i\vartheta_1}z_1,\dots,e^{i\vartheta_n}z_n)=e^{ik\cdot\vartheta}F_k(z),
\qquad\vartheta\in\mathbb{R}^n .
\]
Hence
\[
f(e^{i\vartheta_1}z_1,\dots,e^{i\vartheta_n}z_n)=\sum_{j\in\mathbb{Z}^n}e^{ij\cdot\vartheta}F_j(z),
\]
and since
$(2\pi)^{-n}\int_{[0,2\pi]^n}e^{i(j-k)\cdot\vartheta}\,d\vartheta=\delta_{jk}$
for $j,k\in\mathbb{Z}^n$, we obtain
\[
F_k(z)=(2\pi)^{-n}\int_{[0,2\pi]^n}e^{-ik\cdot\vartheta}
f(e^{i\vartheta_1}z_1,\dots,e^{i\vartheta_n}z_n)\,d\vartheta .
\]
The same averaging, applied to operators, extracts the bands of a Hankel product in the
proof of Lemma~\ref{lem:schattenbands}. By Lemma~\ref{lem:BHY} below, $T_{F_k}$ maps each monomial $z^\alpha$ to a
multiple of $z^{\alpha+k}$; this is what makes the decomposition useful.

For $f=\sum_{a,b}c_{a,b}z^a\bar z^b\in\mathcal{S}$ we write $f=f_h+f_a$, where
$f_h=\sum_a c_{a,0}z^a$ is the \emph{pure holomorphic part} of $f$ and
$f_a=f-f_h$. Every monomial of $f_a$ contains some $\bar z_j$; in particular,
$f_h$ and $f_a$ have no monomials in common, so that
$\deg f=\max\{\deg f_h,\deg f_a\}$.

Finally, $\sim$ means that the quotient of the two sides tends to $1$.

\subsection{Gamma function asymptotics}\label{sec:gamma}

We shall use three standard facts. First, for fixed real $y,y'$,
\begin{equation}\label{eq:gammaratio}
\frac{\Gamma(x+y)}{\Gamma(x+y')}\sim x^{y-y'}\qquad\text{as }x\to+\infty ,
\end{equation}
which follows from Stirling's formula, see \cite[5.11.12]{DLMF}; a full
asymptotic expansion is given in \cite[5.11.13 and 5.11.17]{DLMF}. Second, the trigamma function
$\psi'=(\log\Gamma)''$ satisfies $\psi'(y)=\sum_{k=0}^{\infty}(y+k)^{-2}$ for
$y>0$, see \cite[5.15.1]{DLMF}, so $\psi'$ is positive and decreasing on
$(0,\infty)$. Comparing the series with
$\int_0^\infty(y+t)^{-2}\,dt=\frac1y$, we obtain
\begin{equation}\label{eq:trigamma}
\frac1y\le\psi'(y)\le\frac1y+\frac1{y^2},\qquad y>0 .
\end{equation}
Third, $\psi''(y)=O(y^{-2})$ as $y\to\infty$, see \cite[5.15.9]{DLMF}.

\subsection{Generalised Fock spaces}

Let $m>0$ and $n\ge1$. Let $d\mu_m(z)=e^{-|z|^m}dV(z)$, where $dV$ is the
Lebesgue measure on $\mathbb{C}^n$, let $A^2(\mu_m)$ be the space of entire
functions in $L^2(\mu_m)$, and let $P$ be the orthogonal projection of
$L^2(\mu_m)$ onto $A^2(\mu_m)$. We put
\[
A(s)=\Gamma\Big(\frac{2s+2n}{m}\Big),\qquad B(s)=\Gamma(s+n),\qquad s\ge0 .
\]
Integrating in polar coordinates, where the unit sphere of $\mathbb{C}^n$ has
surface area $2\pi^n/(n-1)!$, and substituting $u=r^m$, we obtain the
moments of $\mu_m$:
\begin{equation}\label{eq:moments}
\begin{split}
m_s:=\int_{\mathbb{C}^n}|z|^{2s}\,d\mu_m(z)
&=\frac{2\pi^n}{(n-1)!}\int_0^\infty r^{2s+2n-1}e^{-r^m}\,dr\\
&=\frac{2\pi^n}{m\,(n-1)!}\,A(s).
\end{split}
\end{equation}
Since $\mu_m$ is radial, that is, invariant under the unitary group of
$\mathbb{C}^n$, the monomials are orthogonal and complete
in $A^2(\mu_m)$, and by \cite[(2.1)]{Hato2007}
\begin{equation}\label{eq:norms}
\|z^\alpha\|^2=\frac{(n-1)!\,m_{|\alpha|}\,\alpha!}{\Gamma(n+|\alpha|)}
=\frac{2\pi^n}{m}\,\frac{A(|\alpha|)}{B(|\alpha|)}\,\alpha! .
\end{equation}
Hence $e_\alpha=z^\alpha/\|z^\alpha\|$, $\alpha\in\mathbb{N}_0^n$, is an
orthonormal basis of $A^2(\mu_m)$. For $m=2$ this is the Fock (Segal--Bargmann)
space and $\|z^\alpha\|^2=\pi^n\alpha!$.

\begin{remark}\label{rem:dilation}
A parameter $\alpha>0$ in the weight can be restored for every $m$: the map
$U\varphi(z)=\alpha^{n/m}\varphi(\alpha^{1/m}z)$ is a unitary operator from
$A^2(\mu_m)$ onto $A^2(e^{-\alpha|z|^m}dV)$, it intertwines the
corresponding projections, and
$UT_fU^{-1}=T^{(\alpha)}_{f(\alpha^{1/m}\,\cdot)}$,
$UH_fU^{-1}=H^{(\alpha)}_{f(\alpha^{1/m}\,\cdot)}$, where $T^{(\alpha)}$ and
$H^{(\alpha)}$ are the operators on $A^2(e^{-\alpha|z|^m}dV)$. Indeed, the same
formula defines a unitary operator from $L^2(\mu_m)$ onto
$L^2(e^{-\alpha|z|^m}dV)$, since the substitution $w=\alpha^{1/m}z$ gives
$dV(z)=\alpha^{-2n/m}dV(w)$ and $\alpha|z|^m=|w|^m$. It maps entire functions
onto entire functions, so it intertwines the projections, and
$UM_fU^{-1}=M_{f(\alpha^{1/m}\,\cdot)}$. A constant factor in the weight, such
as $(\alpha/\pi)^n$ for $F^2_\alpha$, changes neither the projection nor the
operators. The dilation
$f\mapsto f(\alpha^{1/m}\,\cdot)$ maps $\mathcal{S}$ onto itself and preserves
constants, holomorphy, total degrees and the decomposition $f=f_h+f_a$, and it
does not change whether the leading symbol $\sigma_m(F,G)$ of
Section~\ref{sec:leading} vanishes identically. Hence the classifications of
bounded, compact and Schatten class products below hold verbatim for
$e^{-\alpha|z|^m}dV$, and in particular for $F^2_\alpha$. Explicit identities
hold with rescaled symbols: for the Gaussian weight $e^{-\alpha|z|^2}$, for
instance, $T_{\bar z_j}=\alpha^{-1}\partial_j$ and
$H_{\bar z_j}^*H_{\bar z_j}=\alpha^{-1}I$, and in
Proposition~\ref{prop:sharp} and Theorem~\ref{thm:hankelCn} the terms of order
$\gamma$ acquire the factor $\alpha^{-|\gamma|}$.
\end{remark}

\subsection{The key lemma}

The following lemma is just a corrected restatement of
\cite[Lemma~2.4]{Hato2007}, which holds for every radial measure $\mu$ on
$\mathbb{C}^n$ with moments $m_s=\int|z|^{2s}d\mu$ (see
\cite[Section~2]{Hato2007}); here $P_\mu$ is the orthogonal projection of
$L^2(\mu)$ onto the entire functions in $L^2(\mu)$. In \cite{Hato2007} the
statement contains the misprint $\frac{\partial^{|k|}}{\partial z^k}h$ instead
of $\frac{\partial^{|k|}}{\partial z^k}(z^lh)$.

\begin{lemma}\label{lem:BHY}
Assume that $k$ and $l$ are elements of $\mathbb{N}^n_0$. If $h$ is a
holomorphic homogeneous polynomial of degree $d$ with $d+|l|\ge|k|$, then
\begin{equation}\label{eq:BHY}
P_\mu(z^l \bar{z}^k h) = \frac{m_{d+|l|}}{m_{d-|k|+|l|}}
\frac{\Gamma(d+n-|k|+|l|)}{\Gamma(d+n+|l|)} \frac{\partial^{|k|}}{\partial z^k} (z^l h).
\end{equation}
If $d+|l|<|k|$, then $P_\mu(z^l\bar z^kh)=0$.
\end{lemma}

\subsection{Toeplitz and Hankel operators with polynomial symbols}\label{sec:operators}

For $\varphi\in\mathcal{P}$ and every continuous $f$ of polynomial growth, in
particular for $f\in\mathcal{S}$, we have $f\varphi\in L^2(\mu_m)$, because
$|f\varphi|^2$ is bounded by a polynomial in $|z|^2$ and $\mu_m$ has finite
moments of all orders. Hence
\[
T_f\varphi=P(f\varphi),\qquad H_f\varphi=(I-P)(f\varphi),\qquad
\varphi\in\mathcal{P},
\]
are defined on the dense subspace $\mathcal{P}$, and for $f\in\mathcal{S}$ we
have $T_f\mathcal{P}\subset\mathcal{P}$ by Lemma~\ref{lem:BHY}. An operator $X$ from $\mathcal{P}$
into $L^2(\mu_m)$ is called bounded (compact, in the Schatten class $S_p$) if
it extends to a bounded (compact, $S_p$) operator from $A^2(\mu_m)$ into
$L^2(\mu_m)$. Let $H_f^*$ be the adjoint of the densely defined operator $H_f$
from $A^2(\mu_m)$, with domain $\mathcal{P}$, into $L^2(\mu_m)$; we do not
assume that $H_f$ is bounded. For $f,g\in\mathcal{S}$,
Lemma~\ref{lem:hankelform} below shows that $H_g\mathcal{P}$ lies in the domain
of $H_f^*$, and that the Hankel product is given on $\mathcal{P}$ by the
familiar formula
\begin{equation}\label{eq:hankelproduct}
H_f^*H_g=T_{\bar fg}-T_{\bar f}T_g .
\end{equation}
For anti-holomorphic polynomial symbols, \eqref{eq:hankelproduct}, together with
the fact that $H_g\mathcal{P}$ lies in the domain of $H_f^*$, is
\cite[Lemma~2.3 and the remark preceding it]{Hato2007}.

\begin{lemma}\label{lem:hankelform}
For $f,g\in\mathcal{S}$ and $\varphi,\psi\in\mathcal{P}$,
\[
\langle H_g\varphi,H_f\psi\rangle
=\big\langle(T_{\bar fg}-T_{\bar f}T_g)\varphi,\psi\big\rangle .
\]
Hence $H_g\varphi$ lies in the domain of $H_f^*$, and~\eqref{eq:hankelproduct}
holds on $\mathcal{P}$; in particular,
$\langle H_f^*H_g\varphi,\psi\rangle=\langle H_g\varphi,H_f\psi\rangle$.
Consequently, $H_f^*H_g$ depends only on $H_f$ and $H_g$; it is linear in $g$
and conjugate linear in $f$; $H_f$ is bounded (compact) if and only if
$H_f^*H_f$ is bounded (compact); and $H_f=H_{f_a}$, $H_f^*H_g=H_{f_a}^*H_{g_a}$.
\end{lemma}

\begin{proof}
Since $H_g\varphi\perp A^2(\mu_m)$ and $P(f\psi)\in A^2(\mu_m)$,
\[
\begin{split}
\langle H_g\varphi,H_f\psi\rangle&=\langle H_g\varphi,f\psi\rangle
=\langle\bar fg\varphi,\psi\rangle-\langle\bar fP(g\varphi),\psi\rangle\\
&=\langle T_{\bar fg}\varphi,\psi\rangle-\langle T_{\bar f}T_g\varphi,\psi\rangle .
\end{split}
\]
Here $\bar fP(g\varphi)\in\mathcal{S}$, since $P(g\varphi)=T_g\varphi\in\mathcal{P}$
by Lemma~\ref{lem:BHY}, and the last equality holds because
$\langle u,\psi\rangle=\langle Pu,\psi\rangle$ for $u\in L^2(\mu_m)$ and
$\psi\in A^2(\mu_m)$. Since $(T_{\bar fg}-T_{\bar f}T_g)\varphi\in\mathcal{P}\subset A^2(\mu_m)$, the
map $\psi\mapsto\langle H_f\psi,H_g\varphi\rangle
=\langle\psi,(T_{\bar fg}-T_{\bar f}T_g)\varphi\rangle$ is bounded on
$\mathcal{P}$ in the norm of $A^2(\mu_m)$. By the definition of the adjoint, $H_g\varphi$
lies in the domain of $H_f^*$, and
$H_f^*H_g\varphi=(T_{\bar fg}-T_{\bar f}T_g)\varphi$. Taking $g=f$ and $\psi=\varphi$ gives $\|H_f\varphi\|^2=\langle
H_f^*H_f\varphi,\varphi\rangle$. Hence, if $H_f^*H_f$ is bounded, then so is
$H_f$. Conversely, if $H_f$ extends to a bounded operator $X$, then
$H_f^*=X^*$, since the adjoint of a densely defined operator equals that of its
closure; thus $H_f^*H_f=X^*X$ on $\mathcal{P}$, and the statements about
boundedness and compactness reduce to the standard fact that $X$ is compact if
and only if $X^*X$ is. Finally, $f_h\varphi\in\mathcal{P}$, so
$H_{f_h}=0$.
\end{proof}

\subsection{Weights}

We now compute the action of monomial Toeplitz operators on the orthonormal
basis.

\begin{lemma}\label{lem:weights}
Let $m>0$ and $n\ge1$, let $p,q,\alpha\in\mathbb{N}_0^n$, and put $d=|\alpha|$,
$P=|p|$, $Q=|q|$. If $\alpha+p\ge q$, then, in $A^2(\mu_m)$,
\[
T_{z^p\bar z^q}e_\alpha=W_\alpha(p,q)\,e_{\alpha+p-q},\qquad
W_\alpha(p,q)=R_d(P,Q)\prod_{j=1}^n\omega^{(2)}_{\alpha_j}(p_j,q_j),
\]
where
\begin{equation}\label{eq:gaussweight}
\omega^{(2)}_N(a,b)=\frac{(N+a)!}{\sqrt{N!\,(N+a-b)!}},\qquad N,a,b\in\mathbb{N}_0,\ N+a\ge b,
\end{equation}
and
\begin{equation}\label{eq:Rd}
R_d(P,Q)=\frac{A(d+P)}{\sqrt{A(d)\,A(d+P-Q)}}\cdot
\frac{\sqrt{B(d)\,B(d+P-Q)}}{B(d+P)} .
\end{equation}
If $\alpha+p\not\ge q$, then $T_{z^p\bar z^q}e_\alpha=0$.
\end{lemma}

\begin{proof}
If $\alpha+p\not\ge q$, then $\alpha+p\neq q+\beta$ for every
$\beta\in\mathbb{N}_0^n$, so by the orthogonality of the monomials
$\langle z^{\alpha+p}\bar z^q,z^\beta\rangle=\langle z^{\alpha+p},z^{q+\beta}\rangle=0$
for all $\beta$; hence $T_{z^p\bar z^q}z^\alpha=0$, and therefore
$T_{z^p\bar z^q}e_\alpha=0$. Otherwise,
Lemma~\ref{lem:BHY} with $l=p$, $k=q$, $h=z^\alpha$ and~\eqref{eq:moments} give
\[
T_{z^p\bar z^q}z^\alpha
=\frac{A(d+P)}{A(d+P-Q)}\,\frac{B(d+P-Q)}{B(d+P)}\,
\frac{(\alpha+p)!}{(\alpha+p-q)!}\,z^{\alpha+p-q}.
\]
Dividing by $\|z^\alpha\|$, writing $z^{\alpha+p-q}=\|z^{\alpha+p-q}\|e_{\alpha+p-q}$
and using~\eqref{eq:norms} with $|\alpha+p-q|=d+P-Q$, we obtain
\begin{align*}
W_\alpha(p,q)&=\frac{A(d+P)}{A(d+P-Q)}\frac{B(d+P-Q)}{B(d+P)}
\sqrt{\frac{A(d+P-Q)\,B(d)}{B(d+P-Q)\,A(d)}}\\
&\qquad\times\frac{(\alpha+p)!}{\sqrt{\alpha!\,(\alpha+p-q)!}},
\end{align*}
which is the assertion.
\end{proof}

Thus $W_\alpha(p,q)$ is the product of a \emph{radial factor} $R_{|\alpha|}(|p|,|q|)$,
which depends only on $|\alpha|$, $|p|$ and $|q|$, and of the Gaussian
weights; only the radial factor depends on $m$, through $A$. For $m=2$ we have $A=B$ and $R_d\equiv1$, so that
$T_{z^p\bar z^q}e_\alpha=\prod_j\omega^{(2)}_{\alpha_j}(p_j,q_j)\,e_{\alpha+p-q}$;
thus the $\omega^{(2)}$ are the weights of the Gaussian case $m=2$, which
explains the superscript, and for $n=1$ this
is \cite[Lemma~2.1]{Yan2020} on $F^2_1$.

For $m=2$, Lemma~\ref{lem:weights} with $R_d\equiv1$ shows that Toeplitz
operators with polynomial symbols can also be represented as differential
operators with polynomial coefficients.

\begin{lemma}\label{lem:antiwick}
Let $m=2$ and $p,q\in\mathbb{N}_0^n$. Then
\[
T_{z^p\bar z^q}\varphi=\partial^q\big(z^p\varphi\big),\qquad\varphi\in\mathcal{P},
\]
that is, $T_{z^p\bar z^q}=\partial^qM_{z^p}$ on $\mathcal{P}$.
\end{lemma}

\begin{proof}
By linearity it suffices to take $\varphi=e_\alpha$, $\alpha\in\mathbb{N}_0^n$.
If $\alpha+p\not\ge q$, both sides vanish: the left-hand side by
Lemma~\ref{lem:weights}, and the right-hand side because $\alpha_j+p_j<q_j$ for
some $j$, so that $\partial^qz^{\alpha+p}=0$. Otherwise
$\partial^q(z^{\alpha+p})=\frac{(\alpha+p)!}{(\alpha+p-q)!}\,z^{\alpha+p-q}$, and
since $\|z^\beta\|^2=\pi^n\beta!$ for $m=2$,
\begin{align*}
\partial^q(z^pe_\alpha)
&=\frac{(\alpha+p)!}{(\alpha+p-q)!}\,\frac{\|z^{\alpha+p-q}\|}{\|z^\alpha\|}\,
e_{\alpha+p-q}
=\frac{(\alpha+p)!}{\sqrt{\alpha!\,(\alpha+p-q)!}}\,e_{\alpha+p-q}\\
&=\prod_{j=1}^n\omega^{(2)}_{\alpha_j}(p_j,q_j)\,e_{\alpha+p-q}.
\end{align*}
By Lemma~\ref{lem:weights} with $R_d\equiv1$, this is $T_{z^p\bar z^q}e_\alpha$.
\end{proof}

\begin{lemma}\label{lem:Wasymp}
Let $m>0$ and $n\ge1$.
\begin{enumerate}
\item For fixed integers $a,b\ge0$, $\omega^{(2)}_N(a,b)\sim N^{(a+b)/2}$ as
$N\to\infty$.
\item For fixed integers $P,Q\ge0$,
$R_d(P,Q)\sim\big(\frac{2d}{m}\big)^{\frac{P+Q}{m}}d^{-\frac{P+Q}{2}}$ as
$d\to\infty$.
\item Let $\theta\in(0,\infty)^n$, put
$\alpha(N)=(\lfloor\theta_1N\rfloor,\dots,\lfloor\theta_nN\rfloor)$,
$|\theta|=\theta_1+\dots+\theta_n$ and $\theta^{t/2}=\prod_j\theta_j^{t_j/2}$
for $t\in\mathbb{N}_0^n$. Then, for every fixed $\sigma\in\mathbb{Z}^n$,
\begin{equation}\label{eq:Wasymp}
W_{\alpha(N)+\sigma}(p,q)\sim\kappa_\theta(|p|+|q|)\,\theta^{(p+q)/2}\,
N^{\frac{|p|+|q|}{m}}\qquad\text{as }N\to\infty,
\end{equation}
where $\kappa_\theta(t)=(2|\theta|/m)^{t/m}\,|\theta|^{-t/2}$ for $t\ge0$.
\end{enumerate}
\end{lemma}

\begin{proof}
(1) By~\eqref{eq:gammaratio},
$\omega^{(2)}_N(a,b)=\Gamma(N+a+1)\big/\sqrt{\Gamma(N+1)\Gamma(N+a-b+1)}\sim
N^{a-\frac{a-b}{2}}$.
(2) With $x=\frac{2d+2n}{m}$ and~\eqref{eq:gammaratio},
\[
\frac{A(d+P)}{\sqrt{A(d)A(d+P-Q)}}
=\frac{\Gamma(x+\frac{2P}{m})}{\sqrt{\Gamma(x)\,\Gamma(x+\frac{2(P-Q)}{m})}}
\sim x^{\frac{2P}{m}-\frac{P-Q}{m}}=x^{\frac{P+Q}{m}},
\]
and similarly $\sqrt{B(d)B(d+P-Q)}/B(d+P)\sim d^{\frac{P-Q}{2}-P}=d^{-\frac{P+Q}{2}}$.
Since $x\sim\frac{2d}{m}$, (2) follows.
(3) Since $|\alpha(N)+\sigma|\sim|\theta|N$ and
$(\alpha(N)+\sigma)_j\sim\theta_jN$, parts (1) and (2) give
\[
W_{\alpha(N)+\sigma}(p,q)\sim
\Big(\frac{2|\theta|N}{m}\Big)^{\frac{|p|+|q|}{m}}(|\theta|N)^{-\frac{|p|+|q|}{2}}
\prod_j(\theta_jN)^{\frac{p_j+q_j}{2}},
\]
which is~\eqref{eq:Wasymp}.
\end{proof}

The growth exponent $\frac{|p|+|q|}{m}$ in~\eqref{eq:Wasymp} depends only on
the total degree of $z^p\bar z^q$; the individual exponents enter only through
the factor $\theta^{(p+q)/2}$. This is why only the top-degree parts of the
symbols matter in Sections~\ref{sec:toeplitz} and~\ref{sec:hankel}, and why for
$n\ge2$ the direction $\theta$ has to be chosen with care
(Remark~\ref{rem:direction}).

\section{Toeplitz products: the general case}\label{sec:toeplitz}

\begin{theorem}\label{thm:toeplitz}
Let $m>0$, $n\ge1$, and let $f,g\in\mathcal{S}$. Then $T_fT_g$ is bounded on
$A^2(\mu_m)$ if and only if $f=0$, or $g=0$, or $f$ and $g$ are constants.
\end{theorem}

\begin{proof}
If $f=0$ or $g=0$, then $T_fT_g=0$, and constants give multiples of the
identity. Conversely, assume that $T_fT_g$ is bounded with constant $C$, that
$f,g\neq0$, and write
\[
f=\sum_{u\in U}c_u\,u,\qquad g=\sum_{v\in V}d_v\,v
\]
with finite sets $U,V$ of monomials and $c_u,d_v\neq0$. Let
$D=\deg f+\deg g$, and let $F$ and $G$ be the top-degree homogeneous parts of
$f$ and $g$. Writing $W_\alpha(z^p\bar z^q):=W_\alpha(p,q)$,
Lemma~\ref{lem:weights} gives, for all $\alpha$ with $\alpha_j\ge D$ for every
$j$ and all $s\in\mathbb{Z}^n$ with $\alpha+s\in\mathbb{N}_0^n$,
\begin{equation}\label{eq:TfTgcoef}
\langle T_fT_ge_\alpha,e_{\alpha+s}\rangle
=\sum_{\substack{u\in U,\,v\in V\\ \sh(u)+\sh(v)=s}}
c_u\,d_v\,W_{\alpha+\sh(v)}(u)\,W_\alpha(v).
\end{equation}
Let $\alpha=\alpha(N)$ be as in Lemma~\ref{lem:Wasymp}. By~\eqref{eq:Wasymp},
the term of the pair $(u,v)$ is asymptotic to
\[
c_ud_v\,\kappa_\theta(\deg u+\deg v)\,\theta^{(t_u+t_v)/2}N^{(\deg u+\deg v)/m}.
\]
The pairs with $\deg u+\deg v=D$ are exactly the pairs of top-degree
monomials, and $t_u+t_v=t_{uv}$, $\sh(u)+\sh(v)=\sh(uv)$. Grouping these pairs
according to the product $w=uv$, we obtain
\[
\langle T_fT_ge_{\alpha(N)},e_{\alpha(N)+s}\rangle
=\kappa_\theta(D)\,\mathcal{Q}_s\big(\sqrt\theta\big)\,N^{D/m}+o\big(N^{D/m}\big),
\]
where $\sqrt\theta=(\sqrt{\theta_1},\dots,\sqrt{\theta_n})$ and
\[
\mathcal{Q}_s(x)=\sum_{\substack{\deg w=D\\ \sh(w)=s}}[FG]_w\,x^{t_w},
\]
with $[FG]_w$ the coefficient of the monomial $w$ in $FG$. Since polynomials
form an integral domain, $FG\neq0$; choose $s$ such that $[FG]_w\neq0$ for
some $w$ with $\sh(w)=s$. The monomials $w$ in $\mathcal{Q}_s$ have pairwise different
$t_w$, so $\mathcal{Q}_s$ is a non-zero polynomial, and, since a non-zero
polynomial cannot vanish on the open set $(0,\infty)^n$,
$\mathcal{Q}_s(x)\neq0$ for some $x\in(0,\infty)^n$. Taking $\theta_j=x_j^2$, so
that $\sqrt\theta=x$, we get
\[
C\ge\|T_fT_ge_{\alpha(N)}\|\ge|\langle T_fT_ge_{\alpha(N)},e_{\alpha(N)+s}\rangle|
\ge c\,N^{D/m}
\]
with $c=\frac12\kappa_\theta(D)\,|\mathcal{Q}_s(x)|>0$ and all large $N$. Hence
$D=0$, that is, $f$ and $g$ are constants.
\end{proof}

\begin{corollary}\label{cor:toeplitz}
Let $m>0$, $n\ge1$ and $h\in\mathcal{S}$. Then $T_h$ is bounded on
$A^2(\mu_m)$ if and only if $h$ is constant.
\end{corollary}

\begin{proof}
Apply Theorem~\ref{thm:toeplitz} with $g=1$.
\end{proof}

\begin{remark}\label{rem:direction}
The leading symbol of $T_fT_g$ is $FG$, which, for $f,g\neq0$, does not
vanish identically; this is why the answer does not depend on $m$ or $n$. For $n\ge2$, however, the direction
$\theta$ must be chosen with care: for $h=|z_1|^2-|z_2|^2$ we have
$\mathcal{Q}_0(x)=x_1^2-x_2^2$, and indeed on $A^2(\mu_2)$
\[
T_he_\alpha=(\alpha_1-\alpha_2)\,e_\alpha
\]
vanishes on the whole diagonal $\alpha=(N,\dots,N)$, although $T_h$ is
unbounded.
\end{remark}

\section{Toeplitz products: special cases and known results}\label{sec:toeplitzspecial}

In this section we compare Section~\ref{sec:toeplitz} with known results;
this also serves as a sense check of Lemma~\ref{lem:BHY} and
Theorem~\ref{thm:toeplitz}.

\subsection{The case $n=1$}\label{sec:n1}

For $m>0$ and $n=1$ we write
\begin{equation}\label{eq:gamma}
\gamma_s:=\|z^s\|^2=\frac{2\pi}{m}\,\Gamma\Big(\frac{2s+2}{m}\Big),\qquad
e_N=\frac{z^N}{\sqrt{\gamma_N}} .
\end{equation}
Since $B(s)=s!$, the second factor in~\eqref{eq:Rd}
equals $1/\omega^{(2)}_d(P,Q)$ and cancels the Gaussian weight, and
Lemma~\ref{lem:weights} becomes the following statement.

\begin{corollary}\label{cor:monomial}
Let $m>0$, $n=1$, and let $a,b,N\ge0$ be integers. Then
$T_{z^a\bar z^b}e_N=\omega_N(a,b)\,e_{N+a-b}$, where $\omega_N(a,b)=0$ if
$N+a<b$, and otherwise
\begin{equation}\label{eq:omega}
\omega_N(a,b)=\frac{\gamma_{N+a}}{\sqrt{\gamma_N\,\gamma_{N+a-b}}}
=\frac{\Gamma\big(\frac{2N+2a+2}{m}\big)}
{\sqrt{\Gamma\big(\frac{2N+2}{m}\big)\,\Gamma\big(\frac{2N+2a-2b+2}{m}\big)}} .
\end{equation}
Equivalently, $P(z^a\bar z^bz^N)=\frac{\gamma_{N+a}}{\gamma_{N+a-b}}z^{N+a-b}$.
Moreover, for every fixed integer $s$,
\begin{equation}\label{eq:omegaasymp}
\omega_{N+s}(a,b)\sim\Big(\frac{2N}{m}\Big)^{\frac{a+b}{m}}\qquad\text{as }N\to\infty .
\end{equation}
\end{corollary}

\begin{proof}
The formula follows from Lemma~\ref{lem:weights} as explained above; it can
also be checked directly, since $\langle z^{N+a}\bar z^b,z^j\rangle=\gamma_{N+a}\delta_{j,N+a-b}$.
The asymptotics follow from Lemma~\ref{lem:Wasymp} (or directly
from~\eqref{eq:gammaratio}).
\end{proof}

\begin{remark}\label{rem:n1}
\begin{enumerate}
\item For $m=2$ we have $\gamma_s=\pi\,s!$, and~\eqref{eq:omega} becomes
$\omega_N(a,b)=\frac{(N+a)!}{\sqrt{N!(N+a-b)!}}$, which is
\cite[Lemma~2.1]{Yan2020} with $\alpha=1$. The growth exponent
$\frac{a+b}{m}$ in~\eqref{eq:omegaasymp} replaces the exponent
$\frac{a+b}{2}$ obtained from Stirling's formula in \cite{Yan2020}.
\item For $n=1$ and non-zero symbols, Theorem~\ref{thm:toeplitz} with $m=2$ is
\cite[Theorem~1.1]{Yan2020} (for general $\alpha$ use
Remark~\ref{rem:dilation}). For $n=1$ the polynomial $\mathcal{Q}_s$ in the proof of
Theorem~\ref{thm:toeplitz} consists of a single term, so no choice of
direction is needed.
\item The original argument of \cite{Yan2020} also works for every $m>0$. One
splits $f=\sum_{k=k_0}^{k_1}F_k$ into its quasi-homogeneous components
(Section~\ref{sec:prelim}), observes that $T_{F_k}T_{G_l}e_N\in\Span\{e_{N+k+l}\}$, and that the
extreme shift $k_1+l_1$ is attained only by the pair $(F_{k_1},G_{l_1})$.
By~\eqref{eq:omegaasymp}, the coefficient of this pair grows like
$N^{(\deg F_{k_1}+\deg G_{l_1})/m}$, with no cancellation since the exponents
of different monomials in $F_{k_1}$ and $G_{l_1}$ are different. Hence
$F_{k_1},G_{l_1}$, and likewise $F_{k_0},G_{l_0}$, are constants.
\end{enumerate}
\end{remark}

\subsection{The case $m=2$}\label{sec:m2}

For $m=2$ and every $n\ge1$, Lemma~\ref{lem:antiwick} is the familiar
statement that
$T_{\bar z_j}=\partial_j$ is the adjoint of $T_{z_j}=M_{z_j}$ and that
$T_{z^p\bar z^q}=T_{\bar z^q}T_{z^p}$ (anti-Wick ordering), see
\cite[Theorem~6.1 and Section~8]{Hall2000}; it therefore provides an independent check of
Lemma~\ref{lem:BHY}. Toeplitz operators with polynomial symbols compose
according to the formula $T_fT_g=T_{f\sharp g}$ of
Proposition~\ref{prop:sharp}, the polynomial case of Coburn's composition
formula \cite{Coburn2001}. Since, for $f,g\neq0$, the top-degree part of
$f\sharp g$ is $FG$,
where $F$ and $G$ are the top-degree parts of $f$ and $g$, this reduces Theorem~\ref{thm:toeplitz} for $m=2$ to its special case
Corollary~\ref{cor:toeplitz}. For non-zero symbols that are products of
polynomials in one variable each, Theorem~\ref{thm:toeplitz} for $m=2$ is also
contained in
\cite[Theorem~1.1]{Zhang2022}, applied to the Fock--Sobolev space of order~$0$,
which is $A^2(\mu_2)$.

\subsection{Related results}

We relate Theorem~\ref{thm:toeplitz} to Sarason's problem and to compactness
and Schatten classes.

\begin{remark}\label{rem:sarason}
Sarason's problem in its original form concerns products $T_uT_{\bar v}$ with
$u$ and $v$ holomorphic. For $n=1$ and $m\ge2$, Bommier-Hato, Youssfi and
Zhu showed that for $u,v\in A^2(\mu_m)$, not identically zero, $T_uT_{\bar v}$
is bounded if and only if $u=e^{q}$ and $v=c\,e^{-q}$ for a polynomial $q$ of
degree at most $\frac m2$ and a constant $c\neq0$ \cite[Main Theorem]{Hato2017};
their weight $e^{-|z|^{2s}}$, $s\ge1$, is our $\mu_m$ with $m=2s$. For $m=2$
this was proved earlier by Cho, Park and Zhu for every $n\ge1$
\cite[Main Theorem]{Cho2014}, with $q$ linear. This does not contradict
Theorem~\ref{thm:toeplitz}: the two results concern different classes of
symbols, and they agree where these classes overlap. Indeed, if $u$ and $v$
are non-zero holomorphic polynomials, then $T_uT_{\bar v}=T_fT_g$ with $f=u$ and
$g=\bar v$ in $\mathcal{S}$, and both results say that $T_uT_{\bar v}$ is
bounded only if $u$ and $v$ are constants; in \cite{Hato2017} this is because
a polynomial of the form $e^{q}$ has no zeros and is therefore constant. The
non-trivial bounded products of \cite{Hato2017} have non-polynomial symbols
with $uv=c$, so that the product of the symbols stays bounded; in the
polynomial setting, the leading term $FG$ in the proof of
Theorem~\ref{thm:toeplitz} does not vanish identically and always grows. Note also that the
degree bound $\deg q\le\frac m2$ is the same threshold as in
\cite[Theorem~A]{Hato2007} for Hankel operators $H_{\bar q}$.
\end{remark}

\begin{remark}\label{rem:toeplitzschatten}
Theorem~\ref{thm:toeplitz} also settles compactness and Schatten class
membership of Toeplitz products with symbols in $\mathcal{S}$. If $T_fT_g$ is
bounded, then $f=0$, $g=0$, or $f$ and $g$ are constants; in each case $fg$ is
constant and $T_fT_g=fg\,I$. Since
$A^2(\mu_m)$ is infinite-dimensional, $T_fT_g$ is compact, or belongs to a
Schatten class $S_p$ for some $p>0$, if and only if $T_fT_g=0$, that is, $f=0$
or $g=0$. Hence there is no non-trivial Schatten class classification of
Toeplitz products with symbols in $\mathcal{S}$. This is in contrast to Hankel
products: for $m>2$ there are non-zero compact Hankel products, and their
Schatten class membership is studied in Theorem~\ref{thm:hankel}.
\end{remark}

\section{Hankel products: the general case}\label{sec:hankel}

In this section $m>0$ and $n\ge1$ are arbitrary. Following the idea in the
proof of \cite[Theorem~4.2]{Hato2007}, together with the Hankel product
$H_{fg}=H_f^*H_g$ we consider the operator $H=H_{fg}^*H_{fg}$, which is
positive on $\mathcal{P}$ (Lemma~\ref{lem:Hoperator}).

\subsection{The operators $H_{fg}$ and $H$}\label{sec:Hframework}

For $f,g\in\mathcal{S}$ we write
\[
H_{fg}:=H_f^*H_g=T_{\bar fg}-T_{\bar f}T_g ,
\]
an operator from $\mathcal{P}$ into $\mathcal{P}$, see~\eqref{eq:hankelproduct}.

\begin{lemma}\label{lem:Hoperator}
Let $f,g\in\mathcal{S}$.
\begin{enumerate}
\item $H_{gf}$ is the formal adjoint of $H_{fg}$ on $\mathcal{P}$, that is,
$\langle H_{fg}\varphi,\psi\rangle=\langle\varphi,H_{gf}\psi\rangle$ for
$\varphi,\psi\in\mathcal{P}$.
\item The operator $H:=H_{gf}H_{fg}$ maps $\mathcal{P}$ into $\mathcal{P}$ and
$\langle H\varphi,\varphi\rangle=\|H_{fg}\varphi\|^2\ge0$ for
$\varphi\in\mathcal{P}$; in particular, $H$ is positive on $\mathcal{P}$.
\item $H_{fg}$ is bounded if and only if $H$ is bounded, and compact if and
only if $H$ is compact.
\end{enumerate}
\end{lemma}

\begin{proof}
(1) By Lemma~\ref{lem:hankelform},
$\langle H_{fg}\varphi,\psi\rangle=\langle H_g\varphi,H_f\psi\rangle
=\overline{\langle H_{gf}\psi,\varphi\rangle}=\langle\varphi,H_{gf}\psi\rangle$.
(2) Apply (1) with $\psi=H_{fg}\varphi\in\mathcal{P}$.
(3) If $H$ is bounded, then $\|H_{fg}\varphi\|^2\le\|H\|\,\|\varphi\|^2$ by (2).
Conversely, if $H_{fg}$ extends to a bounded operator $X$, then (1) and the
density of $\mathcal{P}$ give $X^*\psi=H_{gf}\psi$ for $\psi\in\mathcal{P}$,
so $H=X^*X$ on $\mathcal{P}$, and $H$ is bounded and positive. Since $X$ is
compact if and
only if $X^*X$ is compact, the statement about compactness follows.
\end{proof}

We write $H=H_{fg}^*H_{fg}$, with the adjoint understood as in
Lemma~\ref{lem:Hoperator}(1). Positivity of $H$ is meant on $\mathcal{P}$: by
Lemma~\ref{lem:Hoperator}(1)--(2) and polarisation,
$\langle H\varphi,\psi\rangle=\langle H_{fg}\varphi,H_{fg}\psi\rangle$ for
$\varphi,\psi\in\mathcal{P}$, so that $H$ is symmetric and
$\langle H\varphi,\varphi\rangle\ge0$ on $\mathcal{P}$. Since $\mathcal{P}$ is
dense in $A^2(\mu_m)$, $H$ is a densely defined positive symmetric operator. By
Lemma~\ref{lem:Hoperator}(3), it is bounded if and only if $H_{fg}$ is, and
then it is the restriction to $\mathcal{P}$ of the bounded positive operator
$X^*X$, where $X$ is the bounded extension of $H_{fg}$.

By Lemma~\ref{lem:weights},
$T_{z^p\bar z^q}e_\alpha\in\Span\{e_{\alpha+p-q}\}$, that is, each Toeplitz
operator with a monomial symbol is a weighted shift. Since $\bar fg$, $\bar f$
and $g$ are finite sums of monomials, $H_{fg}=T_{\bar fg}-T_{\bar f}T_g$ is a
finite linear combination of such weighted shifts and of products of two of
them. Hence, for $f,g\in\mathcal{S}$, there are a finite set
$\Sigma\subset\mathbb{Z}^n$, depending only on $f$ and $g$, and numbers
$c_s(\alpha)$ such that
\begin{equation}\label{eq:bands}
H_{fg}e_\alpha=\sum_{s\in\Sigma}c_s(\alpha)\,e_{\alpha+s},\qquad
\alpha\in\mathbb{N}_0^n,
\end{equation}
with the conventions $e_\beta=0$ if $\beta\notin\mathbb{N}_0^n$ and
$c_s(\alpha)=0$ if $\alpha+s\notin\mathbb{N}_0^n$. We call the
terms with a fixed shift $s$ the \emph{bands} of $H_{fg}$. In terms of the
quasi-homogeneous decompositions $f_a=\sum_kF_k$ and $g_a=\sum_lG_l$
(Section~\ref{sec:prelim}, applied to $f_a$ and $g_a$), the band with shift $s$ is
$\sum_{l-k=s}H_{F_k}^*H_{G_l}$, since $\bar F_k$ has shift $-k$; thus the
bands are the quasi-homogeneous decomposition at the level of operators.

\begin{lemma}\label{lem:bands}
Let $f,g\in\mathcal{S}$ and let $c_s(\alpha)$ be as in~\eqref{eq:bands}.
\begin{enumerate}
\item The diagonal entries of $H$ are
$\langle He_\alpha,e_\alpha\rangle=\sum_{s\in\Sigma}|c_s(\alpha)|^2$.
\item $H_{fg}$ is bounded if and only if $\sup_\alpha|c_s(\alpha)|<\infty$ for
every $s\in\Sigma$, and compact if and only if $c_s(\alpha)\to0$ as
$|\alpha|\to\infty$ for every $s\in\Sigma$.
\item If $\Sigma=\{s\}$ consists of a single shift, then $H$ is diagonal:
$He_\alpha=|c_s(\alpha)|^2e_\alpha$ whenever $\alpha+s\in\mathbb{N}_0^n$.
\end{enumerate}
\end{lemma}

\begin{proof}
(1) follows from Lemma~\ref{lem:Hoperator}(2) and orthonormality.
(2) If $H_{fg}$ is bounded, then $H$ is bounded by
Lemma~\ref{lem:Hoperator}(3), and $|c_s(\alpha)|^2\le\langle He_\alpha,e_\alpha\rangle\le\|H\|$
by (1). If $H_{fg}$ is compact, then $H$ is compact, and
$\langle He_\alpha,e_\alpha\rangle\to0$ because $e_\alpha\to0$ weakly as
$|\alpha|\to\infty$. Conversely, $H_{fg}=\sum_{s\in\Sigma}X_s$ with the
weighted shifts $X_se_\alpha=c_s(\alpha)e_{\alpha+s}$. Since
$\alpha\mapsto\alpha+s$ is injective, $\|X_s\|=\sup_\alpha|c_s(\alpha)|$, and
$X_s$ is a norm limit of finite rank operators if $c_s(\alpha)\to0$.
(3) By Lemma~\ref{lem:Hoperator}(2) and polarisation,
$\langle He_\alpha,e_\beta\rangle=\langle H_{fg}e_\alpha,H_{fg}e_\beta\rangle
=c_s(\alpha)\overline{c_s(\beta)}\,\langle e_{\alpha+s},e_{\beta+s}\rangle$,
which vanishes for $\alpha\neq\beta$.
\end{proof}

Recall that a compact operator $X$ belongs to the Schatten class $S_p$, $p>0$,
if its singular values, i.e.\ the eigenvalues of $(X^*X)^{1/2}$, are
$p$-summable. Thus $H_{fg}\in S_p$ if and only if $H\in S_{p/2}$, and
$H_f\in S_p$ if and only if $H_f^*H_f\in S_{p/2}$.

\begin{lemma}\label{lem:schattenbands}
Let $f,g\in\mathcal{S}$ and let $c_s(\alpha)$, $s\in\Sigma$, be as
in~\eqref{eq:bands}. For $p\ge1$, $H_{fg}\in S_p$ if and only if
$\sum_\alpha|c_s(\alpha)|^p<\infty$ for every $s\in\Sigma$.
\end{lemma}

\begin{proof}
Write $H_{fg}=\sum_{s\in\Sigma}X_s$ as above. Since
$X_s^*X_se_\alpha=|c_s(\alpha)|^2e_\alpha$ (for $\alpha+s\in\mathbb{N}_0^n$),
the singular values of $X_s$ are the numbers $|c_s(\alpha)|$, so $X_s\in S_p$
if and only if $\sum_\alpha|c_s(\alpha)|^p<\infty$. This proves sufficiency,
because $\Sigma$ is finite.

Conversely, let $X\in S_p$ be the bounded extension of $H_{fg}$. For
$\vartheta\in\mathbb{R}^n$ let $U_\vartheta e_\alpha=e^{i\alpha\cdot\vartheta}e_\alpha$;
this is the unitary operator
$\varphi\mapsto\varphi(e^{i\vartheta_1}z_1,\dots,e^{i\vartheta_n}z_n)$. Then
\[
U_\vartheta XU_\vartheta^*e_\alpha=\sum_{s\in\Sigma}e^{is\cdot\vartheta}c_s(\alpha)\,e_{\alpha+s}.
\]
The map $\vartheta\mapsto U_\vartheta XU_\vartheta^*$ is continuous into $S_p$: this is
clear for finite rank operators, which are dense in $S_p$, and
$\|U_\vartheta YU_\vartheta^*\|_{S_p}=\|Y\|_{S_p}$. Hence the Bochner integral
\[
\frac1{(2\pi)^n}\int_{[0,2\pi]^n}e^{-is\cdot\vartheta}\,U_\vartheta XU_\vartheta^*\,d\vartheta
\]
exists in $S_p$. Pairing with $e_\alpha$ and $e_\beta$, which is continuous on
$S_p$, and using the formula above shows that it is the band $X_s$. Moreover
$\|X_s\|_{S_p}\le\|X\|_{S_p}$, since $S_p$ is a Banach space for $p\ge1$. Thus
$X_s\in S_p$ for every $s$. This averaging argument is
that of \cite[Lemmas~5.4 and~5.5]{Hato2007}, carried out in $S_p$.
\end{proof}

\subsection{A composition formula}\label{sec:radial}

For $m=2$, Lemma~\ref{lem:antiwick} gives $T_{z^p\bar z^q}=\partial^qM_{z^p}$
on $\mathcal{P}$. For general $m$, the formula for $T_{z^p\bar z^q}z^\alpha$ in
the proof of Lemma~\ref{lem:weights} differs from $\partial^qM_{z^p}z^\alpha$
only by a factor that depends on $|\alpha|$, but not on $\alpha$ itself. Thus,
on $\mathcal{P}$, a monomial Toeplitz operator on $A^2(\mu_m)$ is the operator
$\partial^qM_{z^p}$ of the case $m=2$ composed with an operator that multiplies
each homogeneous polynomial by a number depending only on its degree. We make
this precise, allowing a power of $|z|^2$ in the symbol.

Let $\mathcal{P}_\ell$ be the space of homogeneous polynomials of
degree $\ell$, let $E=\sum_jz_j\partial_j$ be the Euler operator, so that
$E\varphi=\ell\varphi$ for $\varphi\in\mathcal{P}_\ell$, and for a function
$\lambda$ on $\mathbb{N}_0$ let $\lambda(E)$ be the operator on $\mathcal{P}$
with $\lambda(E)\varphi=\lambda(\ell)\varphi$ for
$\varphi\in\mathcal{P}_\ell$.

For a continuous symbol $f$ of polynomial growth,
$T_f$ and $H_f$ are defined on $\mathcal{P}$ as in Section~\ref{sec:operators}.
For two such symbols with $T_g\mathcal{P}\subset\mathcal{P}$, which holds for
the symbols in Lemma~\ref{lem:radial} below,~\eqref{eq:hankelproduct} and the
identity of Lemma~\ref{lem:hankelform} hold with the same proof.

\begin{lemma}\label{lem:radial}
Let $r\ge0$ be real, $p,q\in\mathbb{N}_0^n$, $P=|p|$ and $Q=|q|$. Then
$T_{|z|^{2r}z^p\bar z^q}=\partial^qM_{z^p}\,\tau(E)$ on $\mathcal{P}$, where
\[
\tau(\ell)=\frac{A(\ell+P+r)}{A(\ell+P-Q)}\,\frac{B(\ell+P-Q)}{B(\ell+P)}\quad\text{if }\ell+P\ge Q,
\]
and $\tau(\ell)=0$ if $\ell+P<Q$.
\end{lemma}

\begin{proof}
Let $\langle\cdot,\cdot\rangle_r$ and $\|\cdot\|_r$ be the inner product and
the norm of $L^2(|z|^{2r}d\mu_m)$. The measure $|z|^{2r}d\mu_m$ is radial with
moments $m_{s+r}$, so the monomials are orthogonal in $L^2(|z|^{2r}d\mu_m)$,
and the first identity in~\eqref{eq:norms}, which holds for every radial
measure \cite[(2.1)]{Hato2007}, gives
\[
\|z^\gamma\|_r^2=\frac{m_{|\gamma|+r}}{m_{|\gamma|}}\,\|z^\gamma\|^2,\qquad
\gamma\in\mathbb{N}_0^n .
\]
Let $\alpha\in\mathbb{N}_0^n$ with $|\alpha|=\ell$. For $\beta\in\mathbb{N}_0^n$,
\[
\langle|z|^{2r}z^{\alpha+p}\bar z^q,z^\beta\rangle
=\langle z^{\alpha+p},z^{\beta+q}\rangle_r ,
\]
which vanishes unless $\beta+q=\alpha+p$. If $\alpha+p\not\ge q$, this never
happens, so $T_{|z|^{2r}z^p\bar z^q}z^\alpha=0=\partial^q(z^pz^\alpha)$.
Otherwise only $\beta=\alpha+p-q$ remains when
$T_{|z|^{2r}z^p\bar z^q}z^\alpha$ is expanded in the orthogonal basis
$(z^\beta)$ of $A^2(\mu_m)$, and by~\eqref{eq:moments} and~\eqref{eq:norms}
\begin{align*}
T_{|z|^{2r}z^p\bar z^q}z^\alpha
&=\frac{\|z^{\alpha+p}\|_r^2}{\|z^{\alpha+p-q}\|^2}\,z^{\alpha+p-q}
=\frac{m_{\ell+P+r}}{m_{\ell+P}}\,\frac{\|z^{\alpha+p}\|^2}{\|z^{\alpha+p-q}\|^2}\,
z^{\alpha+p-q}\\
&=\tau(\ell)\,\frac{(\alpha+p)!}{(\alpha+p-q)!}\,z^{\alpha+p-q},
\end{align*}
and the last expression is $\tau(\ell)\,\partial^q(z^pz^\alpha)$.
\end{proof}

For $r=0$ this is the formula in the proof of Lemma~\ref{lem:weights}, and for
$m=2$ and $r=0$ we have $\tau\equiv1$ (Lemma~\ref{lem:antiwick}).

Put $\rho(s)=A(s)/B(s)$, and let $S_j=M_{z_j}$ and $S_j^*=T_{\bar z_j}$ on
$\mathcal{P}$, so that $S_j^*$ is the adjoint of $S_j$ in $A^2(\mu_m)$,
restricted to $\mathcal{P}$. We write $S^p=S_1^{p_1}\cdots S_n^{p_n}$ and
$S^{*q}=(S_1^*)^{q_1}\cdots(S_n^*)^{q_n}$, and for operators $X,Y$ that map
$\mathcal{P}$ into $\mathcal{P}$ we write $[X,Y]=XY-YX$ for their commutator.
For $m=2$, $S_j^*=\partial_j$.

\begin{proposition}\label{prop:antiwick}
Let $m>0$ and $n\ge1$.
\begin{enumerate}
\item For $p,q\in\mathbb{N}_0^n$ and real $r\ge0$,
$T_{|z|^{2r}z^p\bar z^q}=S^{*q}\,T_{|z|^{2r}}\,S^p$ on $\mathcal{P}$
(anti-Wick form). Here,
for $\varphi\in\mathcal{P}_\ell$,
$S^{*q}\varphi=\frac{\rho(\ell)}{\rho(\ell-|q|)}\,\partial^q\varphi$ (and
$S^{*q}\varphi=0$ if $\ell<|q|$), and
$T_{|z|^{2r}}\varphi=\frac{A(\ell+r)}{A(\ell)}\,\varphi$.
\item For $u=z^a\bar z^b$ and $v=z^c\bar z^d$,
$H_u^*H_v=S^{*a}\,[S^{*d},S^b]\,S^c$ on $\mathcal{P}$.
\item For $p,q\in\mathbb{N}_0^n$, $P=|p|$, $Q=|q|$ and
$\varphi\in\mathcal{P}_\ell$,
\begin{equation}\label{eq:commutator}
\begin{split}
[S^{*q},S^p]\varphi
&=\tau_1(\ell)\sum_{\substack{\gamma\neq0\\ \gamma\le p,\ \gamma\le q}}
\binom{q}{\gamma}\frac{p!}{(p-\gamma)!}\,z^{p-\gamma}\partial^{q-\gamma}\varphi\\
&\quad+\big(\tau_1(\ell)-\tau_2(\ell)\big)\,z^p\partial^q\varphi,
\end{split}
\end{equation}
where $\tau_1(\ell)=\rho(\ell+P)/\rho(\ell+P-Q)$ and
$\tau_2(\ell)=\rho(\ell)/\rho(\ell-Q)$, with $\tau_1(\ell)=0$ if $\ell+P<Q$
and $\tau_2(\ell)=0$ if $\ell<Q$.
\end{enumerate}
\end{proposition}

\begin{proof}
(1) By Lemma~\ref{lem:radial} with $(p,q,r)=(0,\mathbf 1_j,0)$,
$S_j^*\varphi=\frac{\rho(\ell)}{\rho(\ell-1)}\,\partial_j\varphi$ for
$\varphi\in\mathcal{P}_\ell$; these factors telescope, so $S^{*q}$ acts as
stated, and it equals $T_{\bar z^q}$ by Lemma~\ref{lem:radial} with
$(p,q,r)=(0,q,0)$. The case $(0,0,r)$ gives $T_{|z|^{2r}}$. Hence, for
$\varphi\in\mathcal{P}_\ell$,
\[
S^{*q}T_{|z|^{2r}}S^p\varphi=\frac{\rho(\ell+P)}{\rho(\ell+P-Q)}\,
\frac{A(\ell+P+r)}{A(\ell+P)}\,\partial^q(z^p\varphi),
\]
and the constant is $\tau(\ell)$ of Lemma~\ref{lem:radial}.
(2) By (1) with $r=0$, $T_{\bar uv}=S^{*(a+d)}S^{b+c}$ and
$T_{\bar u}T_v=S^{*a}S^bS^{*d}S^c$. The $S_j$ commute, and so do the $S_j^*$,
since $S^{*a}S^{*d}=S^{*(a+d)}$ by (1). Thus~\eqref{eq:hankelproduct} gives
$H_u^*H_v=S^{*a}(S^{*d}S^b-S^bS^{*d})S^c$.
(3) By (1), $S^{*q}S^p\varphi=\tau_1(\ell)\,\partial^q(z^p\varphi)$ and
$S^pS^{*q}\varphi=\tau_2(\ell)\,z^p\partial^q\varphi$. The Leibniz rule gives
$\partial^q(z^p\varphi)=\sum_{\gamma\le p,\,\gamma\le q}\binom{q}{\gamma}
\frac{p!}{(p-\gamma)!}z^{p-\gamma}\partial^{q-\gamma}\varphi$, whose term with
$\gamma=0$ is $z^p\partial^q\varphi$.
\end{proof}

Thus, by Lemma~\ref{lem:hankelform}, every Hankel product $H_f^*H_g$ with
$f,g\in\mathcal{S}$ is an explicit finite sum of differential operators with polynomial coefficients, composed
with Gamma ratios $\lambda(E)$. We call the term with the sum over $\gamma\neq0$
in~\eqref{eq:commutator}, including the factor $\tau_1(\ell)$, the
\emph{Gaussian part} and $z^p\partial^q\,(\tau_1-\tau_2)(E)$ the
\emph{radial part}; the latter vanishes
for $m=2$ (Section~\ref{sec:m2hankel}).

\subsection{Monomial symbols}\label{sec:monomial}

For real $y$ and integers $k\ge0$ we write $(y)_k=y(y+1)\cdots(y+k-1)$ for the
Pochhammer symbol, so that $(y+1)_k=\frac{(y+k)!}{y!}$ for integers $y\ge0$.
We put $\mathfrak a=\log A$, $\mathfrak b=\log B$, and, for a
$C^2$ function $g$ on $[0,\infty)$ and $p,q\ge0$,
\[
\Delta_{p,q}g(y)=g(y+p+q)-g(y+p)-g(y+q)+g(y)
=\int_0^p\!\!\int_0^qg''(y+s+t)\,dt\,ds .
\]
Thus $\Delta_{p,q}g(y)$ is a mixed second difference: for $G(s,t)=g(y+s+t)$ it
is the alternating sum $G(p,q)-G(p,0)-G(0,q)+G(0,0)$ over the corners of the
rectangle $[0,p]\times[0,q]$, and, by the fundamental theorem of calculus
applied in $t$ and then in $s$, it is the integral over that rectangle of the
mixed derivative $\partial_s\partial_tG(s,t)=g''(y+s+t)$.

\begin{lemma}\label{lem:Hmonomial}
Let $a,b,c,d\in\mathbb{N}_0^n$, $u=z^a\bar z^b$ and $v=z^c\bar z^d$. Then
$H_{uv}$ has the single band $s=b+c-a-d$, so that $H=H_{uv}^*H_{uv}$ is
diagonal, and
\begin{gather*}
H_{uv}e_\alpha=\delta_\alpha(u,v)\,e_{\alpha+b+c-a-d},\\
\delta_\alpha(u,v)=W_\alpha(b+c,a+d)-W_{\alpha+c-d}(b,a)\,W_\alpha(c,d),
\end{gather*}
for all $\alpha$ with $\alpha+c\ge d$ and $\alpha+b+c-d\ge a$, in particular for
$\alpha\ge a+d$. If $b=0$ or $d=0$, then $H_{uv}=0$. Moreover, if
$f,g\in\mathcal{S}$, $f_a=\sum_{u\in U}c_u\,u$ and $g_a=\sum_{v\in V}d_v\,v$,
then $H_{fg}=\sum_{u,v}\bar c_u\,d_v\,H_{uv}$, and for all $\alpha$ with large
components the band coefficients in~\eqref{eq:bands} are
\begin{equation}\label{eq:bandcoef}
c_s(\alpha)=\sum_{\sh(v)-\sh(u)=s}\bar c_u\,d_v\,\delta_\alpha(u,v).
\end{equation}
\end{lemma}

\begin{proof}
We have $\bar uv=z^{b+c}\bar z^{a+d}$ and $\bar u=z^b\bar z^a$, so by
Lemma~\ref{lem:weights} both $T_{\bar uv}$ and $T_{\bar u}T_v$ map $e_\alpha$
into $\Span\{e_{\alpha+b+c-a-d}\}$; $H$ is diagonal by
Lemma~\ref{lem:bands}(3). For the stated $\alpha$ we also have
$\alpha+b+c\ge a+d$, and Lemma~\ref{lem:weights} gives the formula for
$\delta_\alpha(u,v)$. If $b=0$ or $d=0$, then $H_u=0$ or $H_v=0$. The last
statement follows from Lemma~\ref{lem:hankelform}.
\end{proof}

\begin{lemma}\label{lem:deltaexact}
Under the assumptions of Lemma~\ref{lem:Hmonomial}, let $\alpha\in\mathbb{N}_0^n$
satisfy $\alpha+c\ge d$ and $\alpha+b+c-d\ge a$. Then
\[
\delta_\alpha(u,v)=W_{\alpha+c-d}(b,a)\,W_\alpha(c,d)\,
\Big(e^{\varepsilon_\alpha}\prod_{j=1}^nr_{\alpha,j}-1\Big),
\]
where
\[
\varepsilon_\alpha=\Delta_{|b|,|d|}(\mathfrak a-\mathfrak b)\big(|\alpha|+|c|-|d|\big),\qquad
r_{\alpha,j}=\frac{(\alpha_j+c_j+1)_{b_j}}{(\alpha_j+c_j-d_j+1)_{b_j}} .
\]
Here $W_{\alpha+c-d}(b,a)\,W_\alpha(c,d)>0$, and $r_{\alpha,j}\ge1$, with
equality if and only if $b_jd_j=0$. In particular, for $m=2$ we have
$\varepsilon_\alpha=0$; then $\delta_\alpha(u,v)>0$ if $b\cdot d\neq0$, and
$H_{uv}=0$ if $b\cdot d=0$.
\end{lemma}

\begin{proof}
By Lemma~\ref{lem:weights} it suffices to compare the Gaussian and the radial
factors of $W_\alpha(b+c,a+d)$ and of $W_{\alpha+c-d}(b,a)W_\alpha(c,d)$.
By~\eqref{eq:gaussweight}, the ratio of the Gaussian factors in the $j$-th
variable is
\[
\frac{\omega^{(2)}_{\alpha_j}(b_j+c_j,a_j+d_j)}
{\omega^{(2)}_{\alpha_j+c_j-d_j}(b_j,a_j)\,\omega^{(2)}_{\alpha_j}(c_j,d_j)}
=\frac{(\alpha_j+b_j+c_j)!\,(\alpha_j+c_j-d_j)!}
{(\alpha_j+b_j+c_j-d_j)!\,(\alpha_j+c_j)!}=r_{\alpha,j}.
\]
For the radial factors, write $\log R_\ell(P,Q)=L_\mathfrak a(\ell;P,Q)-L_\mathfrak b(\ell;P,Q)$
with $L_g(\ell;P,Q)=g(\ell+P)-\frac12g(\ell)-\frac12g(\ell+P-Q)$, see~\eqref{eq:Rd}.
With $\ell=|\alpha|$, a direct computation gives
\begin{multline*}
L_g(\ell;|b+c|,|a+d|)-L_g(\ell+|c|-|d|;|b|,|a|)-L_g(\ell;|c|,|d|)\\
=\Delta_{|b|,|d|}g(\ell+|c|-|d|),
\end{multline*}
so the ratio of the radial factors is $e^{\varepsilon_\alpha}$. The factors $W$ are
positive, and $r_{\alpha,j}=\prod_{i=1}^{b_j}\frac{\alpha_j+c_j+i}{\alpha_j+c_j-d_j+i}$
gives the statement about $r_{\alpha,j}$. For $m=2$ we have $A=B$, hence
$\mathfrak a=\mathfrak b$ and $\varepsilon_\alpha=0$, and $\delta_\alpha(u,v)>0$ if $b\cdot d\neq0$.
If $b\cdot d=0$, then $z^b$ and $\partial^d$ involve disjoint sets of variables
and commute, so by Lemma~\ref{lem:antiwick}
$T_{\bar u}T_v=\partial^az^b\partial^dz^c=\partial^{a+d}z^{b+c}=T_{\bar uv}$
on $\mathcal{P}$, that is, $H_{uv}=0$.
\end{proof}

Lemma~\ref{lem:deltaexact} explains the size of $\delta_\alpha(u,v)$. Let
$|\alpha|\to\infty$ with $\alpha_j\ge c|\alpha|$ for every $j$ and a fixed
$c>0$, so that all components of $\alpha$ grow at the same rate. Then both
terms in the definition of $\delta_\alpha(u,v)$ in Lemma~\ref{lem:Hmonomial}
are of order
$|\alpha|^{D/m}$, $D=\deg u+\deg v$, by Lemma~\ref{lem:Wasymp}; the bracket in
Lemma~\ref{lem:deltaexact} makes their cancellation explicit, since it is of
order $|\alpha|^{-1}$, so that $\delta_\alpha(u,v)$ is of order
$|\alpha|^{D/m-1}$. Moreover, the bracket separates the Gaussian factors
$r_{\alpha,j}$, which do not depend on $m$, from the radial factor
$e^{\varepsilon_\alpha}$: this is the splitting of
Proposition~\ref{prop:antiwick} into a Gaussian and a radial part, now for the
band coefficients, and it produces the two terms of $\Lambda_\theta(u,v)$ in
Lemma~\ref{lem:deltaasymp}. Lemma~\ref{lem:deltaexact} is used in this form for
the upper bound in Lemma~\ref{lem:upper} and for the asymptotics in
Lemma~\ref{lem:deltaasymp}.

\begin{lemma}\label{lem:upper}
Let $a,b\in\mathbb{N}_0^n$ with $b\neq0$, let $u=z^a\bar z^b$, and put
$D_u=\deg u$, so that $D=2D_u$ for the pair $(u,u)$. There is $C>0$ such that
\[
\|H_ue_\alpha\|^2\le C\,(1+|\alpha|)^{\frac{2D_u}{m}-1}
\qquad\text{for all }\alpha\in\mathbb{N}_0^n .
\]
\end{lemma}

\begin{proof}
Put $\ell=|\alpha|$, $P=|a|$, $Q=|b|$ and $t=a+b$, so that $D_u=|t|=P+Q$.
Below, $C$ denotes constants independent of $\alpha$.

\emph{Case 1: $\alpha+a\not\ge b$.} Then $T_ue_\alpha=0$ by
Lemma~\ref{lem:weights}, so $\|H_ue_\alpha\|^2=\|ue_\alpha\|^2
=\|z^{\alpha+t}\|^2/\|z^\alpha\|^2$, and by~\eqref{eq:norms}
and~\eqref{eq:gammaratio}
\[
\|ue_\alpha\|^2=\frac{A(\ell+D_u)\,B(\ell)}{B(\ell+D_u)\,A(\ell)}\,
\frac{(\alpha+t)!}{\alpha!}\le C(1+\ell)^{\frac{2D_u}m-D_u}
\prod_i(\alpha_i+t_i)^{t_i}.
\]
There is $j$ with $\alpha_j<b_j-a_j\le b_j$; thus $\alpha_j$ is bounded and
$t_j\ge1$, so that the product is at most $C(1+\ell)^{D_u-1}$.

\emph{Case 2: $\alpha+a\ge b$.} Then $\|H_ue_\alpha\|^2=\langle
H_{uu}e_\alpha,e_\alpha\rangle=\delta_\alpha(u,u)$ by
Lemmas~\ref{lem:hankelform} and~\ref{lem:Hmonomial}, and
$W_{\alpha+a-b}(b,a)=W_\alpha(a,b)$, since $T_{\bar u}=T_u^*$ on
$\mathcal{P}$. By Lemma~\ref{lem:deltaexact} with $v=u$,
\[
\|H_ue_\alpha\|^2=W_\alpha(a,b)^2\Big(e^{\varepsilon_\alpha}\prod_jr_{\alpha,j}-1\Big),
\qquad \varepsilon_\alpha=\Delta_{Q,Q}(\mathfrak a-\mathfrak b)(\ell+P-Q).
\]
Since $\mathfrak a''(s)=\frac4{m^2}\psi'\big(\frac{2s+2n}m\big)$ and
$\mathfrak b''(s)=\psi'(s+n)$, \eqref{eq:trigamma} gives
$|\mathfrak a''(s)-\mathfrak b''(s)|\le C(1+s)^{-1}$ for $s\ge0$; as $\ell+P-Q\ge0$ and
$\ell+P-Q\ge\ell-Q$, we get $|\varepsilon_\alpha|\le C(1+\ell)^{-1}$. If $b_j=0$, then
$r_{\alpha,j}=1$. If $b_j\ge1$, put $y_j=\alpha_j+a_j\ge b_j$; then
$r_{\alpha,j}=\prod_{i=1}^{b_j}\frac{y_j+i}{y_j-b_j+i}$, and since $y_j\ge
b_j$, each factor lies between $1$ and $1+\frac{b_j(b_j+1)}{y_j+1}$. Hence
$1\le r_{\alpha,j}\le C$ and $r_{\alpha,j}-1\le C(1+\alpha_j)^{-1}$, so that
\[
\Big|e^{\varepsilon_\alpha}\prod_jr_{\alpha,j}-1\Big|\le
C\Big[(1+\ell)^{-1}+\sum_{j\in J}(1+\alpha_j)^{-1}\Big],\qquad
J=\{j:b_j\ge1\}.
\]
By Lemma~\ref{lem:Wasymp}(1)--(2),
\[
W_\alpha(a,b)^2=R_\ell(P,Q)^2\prod_j\omega^{(2)}_{\alpha_j}(a_j,b_j)^2\le
C(1+\ell)^{\frac{2D_u}m-D_u}\prod_i(1+\alpha_i)^{t_i}.
\]
Since
$\prod_i(1+\alpha_i)^{t_i}\le(1+\ell)^{D_u}$ and, for $j\in J$, $t_j\ge1$, so
that $\prod_i(1+\alpha_i)^{t_i}(1+\alpha_j)^{-1}\le(1+\ell)^{D_u-1}$, the claim
follows.
\end{proof}

Let $\Sigma_n^+=\{\theta\in(0,\infty)^n:|\theta|=1\}$ be the open standard
simplex, and for $u=z^a\bar z^b$,
$v=z^c\bar z^d$ and $\theta\in\Sigma_n^+$ put
\[
\Lambda_\theta(u,v)=\sum_{j=1}^n\frac{b_jd_j}{\theta_j}
+\Big(\frac2m-1\Big)|b|\,|d| .
\]

\begin{lemma}\label{lem:deltaasymp}
Under the assumptions of Lemma~\ref{lem:Hmonomial}, put $t=a+b+c+d$ and
$D=|t|$, and let $K\subset\Sigma_n^+$ be compact. Then, as $N=|\alpha|\to\infty$ with
$\theta=\alpha/N\in K$,
\[
\delta_\alpha(u,v)=\Big(\frac2m\Big)^{\frac Dm}\theta^{t/2}N^{\frac Dm-1}
\big(\Lambda_\theta(u,v)+o(1)\big),
\]
uniformly in $\theta\in K$.
\end{lemma}

\begin{proof}
There is $\eta>0$ with $\theta_j\ge\eta$ on $K$, so that $\alpha_j\ge\eta N$,
and $\alpha\ge a+d$ for large $N$. All $O$- and $o$-terms below are uniform in
$\theta\in K$. By~\eqref{eq:trigamma} and Section~\ref{sec:gamma},
$(\mathfrak a-\mathfrak b)''(y)=\big(\frac2m-1\big)\frac1y+O(y^{-2})$ and
$(\mathfrak a-\mathfrak b)'''(y)=O(y^{-2})$. Since
$\Delta_{p,q}g(y)=pq\,g''(y)+O(\sup_{[y,y+p+q]}|g'''|)$, we get
$\varepsilon_\alpha=\big(\frac2m-1\big)\frac{|b|\,|d|}N+O(N^{-2})$. Moreover
$\log r_{\alpha,j}=\frac{b_jd_j}{\alpha_j}+O(\alpha_j^{-2})
=\frac{b_jd_j}{\theta_jN}+O(N^{-2})$. Hence
$e^{\varepsilon_\alpha}\prod_jr_{\alpha,j}-1=\frac{\Lambda_\theta(u,v)}N+O(N^{-2})$.
Next, by Lemma~\ref{lem:Wasymp}(1)--(2), uniformly because $\alpha_j\ge\eta N$,
\begin{align*}
W_{\alpha+c-d}(b,a)\,W_\alpha(c,d)&=\Big(\frac{2N}m\Big)^{\frac Dm}N^{-\frac D2}
\prod_j\alpha_j^{t_j/2}\big(1+o(1)\big)\\
&=\Big(\frac2m\Big)^{\frac Dm}\theta^{t/2}N^{\frac Dm}\big(1+o(1)\big),
\end{align*}
and Lemma~\ref{lem:deltaexact} gives the claim.
\end{proof}

\subsection{The leading symbol}\label{sec:leading}

Lemmas~\ref{lem:hankelform}, \ref{lem:bands}, \ref{lem:schattenbands}
and~\ref{lem:upper} already give the sufficiency part of
Theorem~\ref{thm:hankel}. For the necessity part we need lower bounds for the
band coefficients, which may cancel when $f_a$ or $g_a$ has several monomials;
they are controlled by the leading symbol.

For $F,G\in\mathcal{S}$ let $\bar E=\sum_j\bar z_j\partial_{\bar z_j}$ be the
anti-holomorphic Euler operator, so that $\bar E(z^a\bar z^b)=|b|\,z^a\bar z^b$,
and define, for $z\neq0$,
\begin{equation}\label{eq:sigma}
\sigma_m(F,G)=\sum_{j=1}^n\overline{\partial_{\bar z_j}F}\;\partial_{\bar z_j}G
+\Big(\frac2m-1\Big)\frac{\overline{\bar EF}\;\bar EG}{|z|^2}.
\end{equation}
For an interpretation of $\sigma_m$ in terms of the radial and tangential
components of $\partial_{\bar z}F$ and $\partial_{\bar z}G$ see
Section~\ref{sec:phisigma}.

With $\bar E_j=\bar z_j\partial_{\bar z_j}$, so that $\bar E=\sum_j\bar E_j$ and
$\bar E_j(z^a\bar z^b)=b_j\,z^a\bar z^b$, we have, where all $z_j\neq0$,
\[
\sigma_m(F,G)=\sum_{j=1}^n\frac{\overline{\bar E_jF}\;\bar E_jG}{|z_j|^2}
+\Big(\frac2m-1\Big)\frac{\overline{\bar EF}\;\bar EG}{|z|^2}.
\]
Hence, for monomials $u=z^a\bar z^b$ and $v=z^c\bar z^d$ and $z$ with $|z|=1$
and $\theta_j=|z_j|^2>0$, $\sigma_m(u,v)=\bar uv\,\Lambda_\theta(u,v)$. Writing
$z_j=\sqrt{\theta_j}\,e^{i\vartheta_j}$, we have
$\bar uv=\theta^{t/2}e^{is\cdot\vartheta}$ with $t=a+b+c+d$ and
$s=\sh(v)-\sh(u)$. Hence, if $F=\sum_{u\in U_F}c_u\,u$ and
$G=\sum_{v\in V_G}d_v\,v$ are homogeneous,
\begin{equation}\label{eq:sigmafourier}
\sigma_m(F,G)(z)=\sum_{s\in\mathbb{Z}^n}\hat\sigma_s(\theta)\,e^{is\cdot\vartheta},
\end{equation}
where
\[
\hat\sigma_s(\theta)=\sum_{\substack{u\in U_F,\,v\in V_G\\ \sh(v)-\sh(u)=s}}
\bar c_u\,d_v\,\theta^{(t_u+t_v)/2}\,\Lambda_\theta(u,v),
\]
that is, $\hat\sigma_s(\theta)$ is the $s$-th angular Fourier coefficient of
$\sigma_m(F,G)$ at $|z_j|^2=\theta_j$.

\begin{lemma}\label{lem:bandleading}
Let $f,g\in\mathcal{S}$ with $f_a,g_a\neq0$, let $F,G$ be the top-degree parts
of $f_a,g_a$, let $D=\deg f_a+\deg g_a$, and let $K\subset\Sigma_n^+$ be
compact. Then, for every $s$, as $N=|\alpha|\to\infty$ with
$\theta=\alpha/N\in K$,
\[
c_s(\alpha)=\Big(\frac2m\Big)^{\frac Dm}N^{\frac Dm-1}\big(\hat\sigma_s(\theta)+o(1)\big),
\]
uniformly in $\theta\in K$.
\end{lemma}

\begin{proof}
Use~\eqref{eq:bandcoef} and Lemma~\ref{lem:deltaasymp}. The pairs $(u,v)$ with
$\deg u+\deg v<D$ contribute $O\big(N^{\frac{D-1}m-1}\big)$, and the pairs with
$\deg u+\deg v=D$ are exactly the pairs of monomials of $F$ and $G$.
\end{proof}

\begin{lemma}\label{lem:sigmanonzero}
Let $F,G\in\mathcal{S}$ be homogeneous and non-holomorphic.
\begin{enumerate}
\item If $\sigma_m(F,G)$ does not vanish identically, then there are
$s\in\mathbb{Z}^n$, a compact set $K\subset\Sigma_n^+$ with non-empty interior
in $\Sigma_n^+$, and $c>0$ such that $|\hat\sigma_s|\ge c$ on $K$.
\item $\sigma_m(F,G)$ does not vanish identically if $n=1$ or $G=F$.
\end{enumerate}
\end{lemma}

\begin{proof}
(1) For $r>0$ we have
$\sigma_m(F,G)(rz)=r^{\deg F+\deg G-2}\,\sigma_m(F,G)(z)$, so
$\sigma_m(F,G)$ does not vanish identically on the dense subset of the unit
sphere where all $z_j\neq0$. By~\eqref{eq:sigmafourier}, $\hat\sigma_s(\theta)\neq0$
for some $s$ and $\theta\in\Sigma_n^+$. Since $\hat\sigma_s$ is continuous on
$\Sigma_n^+$, we may take for $K$ a compact neighbourhood of $\theta$.
(2) For $n=1$, $\bar EF=\bar z\,\partial_{\bar z}F$, so
$\sigma_m(F,G)=\frac2m\,\overline{\partial_{\bar z}F}\,\partial_{\bar z}G$,
which is a product of non-zero polynomials. For $G=F$, the Cauchy--Schwarz
inequality $|\bar EF|^2\le|z|^2\sum_j|\partial_{\bar z_j}F|^2$ gives
\[
\sigma_m(F,F)\ge\min\Big\{1,\frac2m\Big\}\sum_{j=1}^n|\partial_{\bar z_j}F|^2,
\]
and $\partial_{\bar z_j}F\neq0$ for some $j$.
\end{proof}

For $n\ge2$ the leading symbol can vanish, but only for special values of $m$.
We call $|b|$ the \emph{$\bar z$-degree} of the monomial $z^a\bar z^b$.

\begin{proposition}\label{prop:sigmavanish}
Let $n\ge2$ and $m>0$, and let $F,G\in\mathcal{S}$ be non-zero and
homogeneous, all of whose monomials contain some $\bar z_j$. Let $\hat p$ be the largest
$\bar z$-degree of the monomials of $F$ and $\hat q$ the smallest
$\bar z$-degree of the monomials of $G$, let $F_1$ and $G_1$ be the sums of the
terms of $F$ and $G$ of $\bar z$-degree $\hat p$ and $\hat q$, respectively,
and write $F_1=|z|^{2r}F_1'$ and $G_1=|z|^{2t}G_1'$ with $r,t\in\mathbb{N}_0$
and $F_1',G_1'\in\mathcal{S}$ not divisible by $|z|^2$, that is, $|z|^{2r}$ and
$|z|^{2t}$ are the largest powers of $|z|^2$ that divide $F_1$ and $G_1$ in
$\mathcal{S}$. If
$\sigma_m(F,G)\equiv0$, then
\begin{equation}\label{eq:vanish}
\frac2m\,\hat p\hat q=(\hat p-r)(\hat q-t)\qquad\text{and}\qquad
\sum_{j=1}^n\overline{\partial_{\bar z_j}F_1'}\;\partial_{\bar z_j}G_1'=0 .
\end{equation}
In particular, $r<\hat p$, $t<\hat q$, and
$m=\frac{2\hat p\hat q}{(\hat p-r)(\hat q-t)}$ is a rational number with
$m\ge2$. Conversely, if $F=F_1$ and $G=G_1$ and~\eqref{eq:vanish} holds, then
$\sigma_m(F,G)\equiv0$.
\end{proposition}

\begin{proof}
By Section~\ref{sec:prelim} we may regard $\mathcal{S}$ as the polynomial ring
in the independent variables $z_j$ and $w_j=\bar z_j$. For $h\in\mathcal{S}$
let $\tilde h\in\mathcal{S}$ be the polynomial with
$\tilde h(z,\bar z)=\overline{h(z)}$, obtained from $h$ by conjugating the
coefficients and interchanging $z$ and $w$. Then
$\overline{\partial_{w_j}h}=\partial_{z_j}\tilde h$ and
$\overline{\bar Eh}=E\tilde h$, where $E=\sum_jz_j\partial_{z_j}$ and
$\bar E=\sum_jw_j\partial_{w_j}$. Put $\zeta=|z|^2=\sum_jz_jw_j$, $c=1-\frac2m$
and $\langle X,Y\rangle_\circ=\sum_jX_jY_j$. Then~\eqref{eq:sigma} becomes
\[
\zeta\,\sigma_m(F,G)=\zeta\,\langle\nabla_z\tilde F,\nabla_wG\rangle_\circ
-c\,(E\tilde F)(\bar EG).
\]
Write $\tilde F=\sum_k\tilde F_{(k)}$ and $G=\sum_lG_{(l)}$, where
$\tilde F_{(k)}$ and $G_{(l)}$ are the parts of $z$-degree $k$ and $l$; thus
$\tilde F_{(k)}$ comes from the terms of $F$ of $\bar z$-degree $k$. Since $F$
and $G$ are homogeneous, the bidegree of
$\zeta\langle\nabla_z\tilde F_{(k)},\nabla_wG_{(l)}\rangle_\circ
-c\,(E\tilde F_{(k)})(\bar EG_{(l)})$ depends only on $k+l$, and $k+l$ is
maximal only for $k=\hat p$ and $l=\deg G-\hat q$. Hence, if
$\sigma_m(F,G)\equiv0$, then $\tilde F_1$ and $G_1$ satisfy
\begin{equation}\label{eq:vanishtop}
\zeta\,\langle\nabla_z\tilde F_1,\nabla_wG_1\rangle_\circ
=c\,\hat p\hat q\,\tilde F_1G_1,
\end{equation}
since $E\tilde F_1=\hat p\tilde F_1$ and $\bar EG_1=\hat qG_1$. Now
$\tilde F_1=\zeta^r\tilde F_1'$ and $G_1=\zeta^tG_1'$, where $\zeta$ divides
neither $\tilde F_1'$ nor $G_1'$, because $\tilde\zeta=\zeta$. Using
$\nabla_z\zeta=w$, $\nabla_w\zeta=z$,
$\langle w,\nabla_wG_1'\rangle_\circ=(\hat q-t)G_1'$ and
$\langle\nabla_z\tilde F_1',z\rangle_\circ=(\hat p-r)\tilde F_1'$, a direct
computation gives
\[
\zeta\,\langle\nabla_z\tilde F_1,\nabla_wG_1\rangle_\circ=\zeta^{r+t}\big[
\big(\hat p\hat q-(\hat p-r)(\hat q-t)\big)\tilde F_1'G_1'
+\zeta\,\langle\nabla_z\tilde F_1',\nabla_wG_1'\rangle_\circ\big].
\]
Hence~\eqref{eq:vanishtop} is equivalent to
\[
\zeta\,\langle\nabla_z\tilde F_1',\nabla_wG_1'\rangle_\circ
=\Big((\hat p-r)(\hat q-t)-\frac2m\,\hat p\hat q\Big)\tilde F_1'G_1' .
\]
For $n\ge2$ the quadratic polynomial $\zeta$ is irreducible: a factorisation
into two linear forms would give the quadratic form $\zeta$ rank at most $2$,
whereas its rank is $2n\ge4$. Hence $\zeta$ is a prime element of the factorial
ring $\mathcal{S}$, and it does not divide $\tilde F_1'G_1'$. Therefore both
sides vanish. Since
$\langle\nabla_z\tilde F_1',\nabla_wG_1'\rangle_\circ
=\sum_j\overline{\partial_{\bar z_j}F_1'}\,\partial_{\bar z_j}G_1'$, this
is~\eqref{eq:vanish}. As $\hat p,\hat q\ge1$, the left-hand side of the first
identity in~\eqref{eq:vanish} is positive, so $(\hat p-r)(\hat q-t)>0$. Since
the factor $|z|^{2r}$ of $F_1$ has $\bar z$-degree $r$, we have $r\le\hat p$,
and similarly $t\le\hat q$; hence $r<\hat p$, $t<\hat q$, and
$\frac2m=\frac{(\hat p-r)(\hat q-t)}{\hat p\hat q}\le1$. Conversely, if $F=F_1$
and $G=G_1$, then~\eqref{eq:vanish} implies~\eqref{eq:vanishtop} by the same
computation, and~\eqref{eq:vanishtop} is the identity $\zeta\,\sigma_m(F,G)=0$.
\end{proof}

\begin{corollary}\label{cor:sigmanonzero}
Let $F,G\in\mathcal{S}$ be non-zero and homogeneous, all of whose monomials
contain some $\bar z_j$. Then $\sigma_m(F,G)$ does not vanish identically if $0<m<2$ or if
$m$ is irrational. For fixed $F$ and $G$, it vanishes identically for at most
one $m>0$, and this $m$ is rational and at least $2$.
\end{corollary}

\begin{proof}
For $n=1$ this follows from Lemma~\ref{lem:sigmanonzero}(2). Let $n\ge2$.
By~\eqref{eq:sigma}, $\sigma_m(F,G)=(A-B)+\frac2m\,B$, where
$A=\sum_j\overline{\partial_{\bar z_j}F}\,\partial_{\bar z_j}G$ and
$B=\overline{\bar EF}\,\bar EG/|z|^2$ do not depend on $m$. Since every monomial of $F$ and $G$
contains some $\bar z_j$, we have $\bar EF\neq0$ and $\bar EG\neq0$, so
$B\not\equiv0$. Hence $\sigma_m(F,G)\equiv0$ for at most one $m>0$. By
Proposition~\ref{prop:sigmavanish}, which applies since $\hat p$, $\hat q$, $r$
and $t$ depend only on $F$ and $G$, this $m$ is rational and at least $2$.
\end{proof}

\subsection{The main result}

We can now prove Theorem~\ref{main:hankel}.

\begin{theorem}\label{thm:hankel}
Let $m>0$, $n\ge1$ and $f,g\in\mathcal{S}$. If $f$ or $g$ is holomorphic, then
$H_f^*H_g=0$. Otherwise, put $D=\deg f_a+\deg g_a$, and let $F,G$ be the
top-degree parts of $f_a,g_a$. Then:
\begin{enumerate}
\item if $D\le m$, then $H_f^*H_g$ is bounded on $A^2(\mu_m)$;
\item if $D<m$, then $H_f^*H_g$ is compact;
\item if $p>0$ and $p\big(1-\frac Dm\big)>n$, then $H_f^*H_g\in S_p$;
\item if $\sigma_m(F,G)$ does not vanish identically, the converses of
(1)--(3) hold. This is the case if $n=1$ or $g=f$, and, for given $f$ and $g$,
for all $m>0$ with at most one exception, which is a rational number $m\ge2$;
in particular, it is the case if $0<m<2$ or $m$ is irrational.
\end{enumerate}
\end{theorem}

\begin{proof}
If $f$ or $g$ is holomorphic, then $H_f=0$ or $H_g=0$. Assume that
$f_a,g_a\neq0$, and let $D_f=\deg f_a$, $D_g=\deg g_a$.

(1)--(3) By Lemma~\ref{lem:upper} and the triangle inequality,
$\|H_fe_\beta\|\le C(1+|\beta|)^{\frac{D_f}m-\frac12}$ for all $\beta$, and
similarly for $g$. By Lemma~\ref{lem:hankelform},
\[
c_s(\alpha)=\langle H_{fg}e_\alpha,e_{\alpha+s}\rangle
=\langle H_ge_\alpha,H_fe_{\alpha+s}\rangle,
\]
so the Cauchy--Schwarz inequality gives
\begin{equation}\label{eq:bandupper}
|c_s(\alpha)|\le C(1+|\alpha|)^{\frac Dm-1}
\end{equation}
for all $s\in\Sigma$ and $\alpha$. If $D\le m$ (resp.\ $D<m$), then every
$c_s(\alpha)$ is bounded (resp.\ tends to $0$), and $H_{fg}$ is bounded
(resp.\ compact) by Lemma~\ref{lem:bands}(2). If $p\big(1-\frac Dm\big)>n$,
then $p>n\ge1$, and since there are at most $C(1+d)^{n-1}$ multi-indices with
$|\alpha|=d$, \eqref{eq:bandupper} gives
$\sum_\alpha|c_s(\alpha)|^p\le C\sum_d(1+d)^{n-1+p(\frac Dm-1)}<\infty$; thus
$H_{fg}\in S_p$ by Lemma~\ref{lem:schattenbands}.

(4) By Lemma~\ref{lem:sigmanonzero}(2) and Corollary~\ref{cor:sigmanonzero},
$\sigma_m(F,G)$ does not vanish identically in the cases listed in~(4). Assume
that $\sigma_m(F,G)\not\equiv0$. By Lemma~\ref{lem:sigmanonzero}(1), there are
$s$, $K$ and $c>0$ with
$|\hat\sigma_s|\ge c$ on $K$, and by Lemma~\ref{lem:bandleading} there is $R$ such
that
\[
|c_s(\alpha)|\ge\frac c2\Big(\frac2m\Big)^{\frac Dm}|\alpha|^{\frac Dm-1}
\qquad\text{for all }\alpha\in\mathcal{C}:=\{\alpha:|\alpha|\ge R,\ \alpha/|\alpha|\in K\}.
\]
The number of $\alpha\in\mathcal{C}$ with $|\alpha|=d$ is at least
$c'd^{\,n-1}$ for large $d$. For $n=1$ this is clear, since
$\Sigma_1^+=\{1\}$ and there is one $\alpha$ of each degree. For $n\ge2$, since
$K$ has non-empty interior in $\Sigma_n^+$, there are $x\in(0,1)^{n-1}$ and
$\eta>0$ with $\sum_{i<n}(x_i+\eta)<1$ such that $K$ contains every $\theta$
with $\theta_i\in[x_i,x_i+\eta]$ for $i<n$ and
$\theta_n=1-\sum_{i<n}\theta_i$. For $d\ge R$, each choice of
$\alpha_1,\dots,\alpha_{n-1}$ with $\alpha_i/d\in[x_i,x_i+\eta]$ determines
$\alpha_n=d-\sum_{i<n}\alpha_i>0$ and gives $\alpha\in\mathcal{C}$, and there
are at least $(\eta d-1)^{n-1}$ such choices. If
$H_{fg}$ is bounded (resp.\ compact), then $c_s(\alpha)$ is bounded (resp.\
tends to $0$) by Lemma~\ref{lem:bands}(2), so $D\le m$ (resp.\ $D<m$). If
$H_{fg}\in S_p$ with $p\ge1$, then $\sum_{\alpha\in\mathcal{C}}|c_s(\alpha)|^p<\infty$
by Lemma~\ref{lem:schattenbands}, which forces
$n-1+p\big(\frac Dm-1\big)<-1$, that is, $p\big(1-\frac Dm\big)>n$. If
$H_{fg}\in S_p$ with $p<1$, then $H_{fg}\in S_1$, which is impossible by the
case $p=1$, since $1-\frac Dm<1\le n$.
\end{proof}

\begin{corollary}\label{cor:single}
Let $m>0$, $n\ge1$ and $f\in\mathcal{S}$ with $f_a\neq0$, and put
$D=\deg f_a$. Then $H_f$ is bounded on $A^2(\mu_m)$ if and only if
$D\le\frac m2$, compact if and only if $D<\frac m2$, and, for $p>0$,
$H_f\in S_p$ if and only if $p>2n$ and $D<\frac{m(p-2n)}{2p}$.
\end{corollary}

\begin{proof}
By Lemma~\ref{lem:hankelform}, $H_f$ is bounded (compact) if and only if
$H_f^*H_f$ is, and $H_f\in S_p$ if and only if $H_f^*H_f\in S_{p/2}$. Apply
Theorem~\ref{thm:hankel} with $g=f$, so that $2D$ replaces $D$: the condition
$\frac p2\big(1-\frac{2D}m\big)>n$ is equivalent to $m(p-2n)>2pD$, that is,
$p>2n$ and $D<\frac{m(p-2n)}{2p}$.
\end{proof}

\subsection{The case $m=2$}\label{sec:m2hankel}

For $m=2$ the function $\rho$ is constant, $S_j^*=\partial_j$, and
$\tau_1=\tau_2=1$ in~\eqref{eq:commutator}, so that the radial part vanishes.
To write the Gaussian part as a Toeplitz operator we reorder it.

\begin{lemma}\label{lem:reorder}
Let $a,d\ge0$ be integers. On polynomials in one variable,
\[
z^a\partial^d=\sum_{k=0}^{\min\{a,d\}}(-1)^k\,k!\binom{a}{k}\binom{d}{k}\,
\partial^{d-k}z^{a-k}.
\]
Consequently, for $p,s\in\mathbb{N}_0^n$, on $\mathcal{P}$,
\[
z^p\partial^s=\sum_{\gamma\le p,\ \gamma\le s}(-1)^{|\gamma|}\,\gamma!
\binom{p}{\gamma}\binom{s}{\gamma}\,\partial^{s-\gamma}z^{p-\gamma}.
\]
\end{lemma}

\begin{proof}
Apply both sides to $z^N$. If $N+a<d$, both sides vanish:
$\partial^dz^N=0$, and $\partial^{d-k}z^{N+a-k}=0$ for every $k$, since
$N+a-k<d-k$. Let $N+a\ge d$. The left-hand side gives
$d!\binom{N}{d}z^{N+a-d}$, which is $0$ if $N<d$. Since
$\partial^{d-k}z^{N+a-k}=(d-k)!\binom{N+a-k}{d-k}z^{N+a-d}$ and
$k!\binom{d}{k}(d-k)!=d!$, the right-hand side gives
\[
d!\sum_{k}(-1)^k\binom{a}{k}\binom{N+a-k}{d-k}\,z^{N+a-d}
=d!\binom{N}{d}z^{N+a-d},
\]
by the inclusion--exclusion identity
$\sum_k(-1)^k\binom{a}{k}\binom{M-k}{d-k}=\binom{M-a}{d}$ with $M=N+a$, which
counts the $d$-element subsets of an $M$-element set avoiding a fixed
$a$-element subset. The several-variable formula
follows because operators in different variables commute.
\end{proof}

\begin{proposition}\label{prop:sharp}
Let $m=2$. For $f,g\in\mathcal{S}$ we have $T_fT_g=T_{f\sharp g}$ on
$\mathcal{P}$, where
\begin{equation}\label{eq:sharp}
f\sharp g=\sum_{\gamma\in\mathbb{N}_0^n}\frac{(-1)^{|\gamma|}}{\gamma!}\,
\big(\partial_z^\gamma f\big)\big(\partial_{\bar z}^\gamma g\big)
\end{equation}
(a finite sum).
\end{proposition}

\begin{proof}
For $f=z^p\bar z^q$ and $g=z^r\bar z^s$, Lemmas~\ref{lem:antiwick}
and~\ref{lem:reorder} give
\[
T_fT_g=\partial^qz^p\partial^sz^r=\sum_\gamma(-1)^{|\gamma|}\gamma!
\binom{p}{\gamma}\binom{s}{\gamma}\,T_{z^{p+r-\gamma}\bar z^{q+s-\gamma}},
\]
and these are the terms of~\eqref{eq:sharp}. The general case follows by
bilinearity.
\end{proof}

\begin{theorem}\label{thm:hankelCn}
Let $m=2$, $n\ge1$ and $f,g\in\mathcal{S}$. Then $H_f^*H_g=T_{\Phi(f,g)}$ on
$\mathcal{P}$, where
\begin{equation}\label{eq:Phi}
\Phi(f,g)=\sum_{\gamma\in\mathbb{N}_0^n\setminus\{0\}}\frac{(-1)^{|\gamma|+1}}{\gamma!}\,
\overline{\partial_{\bar z}^\gamma f}\;\partial_{\bar z}^\gamma g ;
\end{equation}
the sum is finite, since $\partial_{\bar z}^\gamma f=0$ for $|\gamma|>\deg f$.
Consequently, $H_f^*H_g$ is bounded if and only if $\Phi(f,g)$ is a constant
$c$, in which case $H_f^*H_g=c\,I$; and $H_f^*H_g$ is compact, or belongs to
some Schatten class $S_p$, if and only if $\Phi(f,g)=0$.
\end{theorem}

\begin{proof}
Both sides are conjugate linear in $f$ and linear in $g$
(Lemma~\ref{lem:hankelform}), so let $u=z^a\bar z^b$ and $v=z^c\bar z^d$. By
Lemma~\ref{lem:reorder},
\[
[\partial^d,z^b]=\sum_{\gamma\neq0}(-1)^{|\gamma|+1}\gamma!
\binom{b}{\gamma}\binom{d}{\gamma}\,\partial^{d-\gamma}z^{b-\gamma},
\]
so Proposition~\ref{prop:antiwick}(2) and Lemma~\ref{lem:antiwick} give
\[
H_u^*H_v=\partial^a[\partial^d,z^b]z^c=\sum_{\gamma\neq0}(-1)^{|\gamma|+1}\gamma!
\binom{b}{\gamma}\binom{d}{\gamma}\,T_{z^{b+c-\gamma}\bar z^{a+d-\gamma}} .
\]
Since $\frac1{\gamma!}\overline{\partial_{\bar z}^\gamma u}\,
\partial_{\bar z}^\gamma v=\gamma!\binom{b}{\gamma}\binom{d}{\gamma}\,
z^{b+c-\gamma}\bar z^{a+d-\gamma}$, this is $T_{\Phi(u,v)}$. The rest follows
from Corollary~\ref{cor:toeplitz}, since $c\,I$ is compact, or in a Schatten
class, only for $c=0$.
\end{proof}

By~\eqref{eq:sharp} and $\partial_z^\gamma\bar f=\overline{\partial_{\bar z}^\gamma f}$
(Section~\ref{sec:prelim}), the terms of $\bar f\sharp g$ are
$\frac{(-1)^{|\gamma|}}{\gamma!}\,\overline{\partial_{\bar z}^\gamma f}\,
\partial_{\bar z}^\gamma g$, and the term with $\gamma=0$ is $\bar fg$. Hence
\[
\Phi(f,g)=\bar fg-\bar f\sharp g ,
\]
which is the identity $H_f^*H_g=T_{\bar fg}-T_{\bar f}T_g=T_{\bar fg-\bar f\sharp g}$
of~\eqref{eq:hankelproduct} and Proposition~\ref{prop:sharp}, written in terms
of symbols; this explains why the term with $\gamma=0$ is absent
from~\eqref{eq:Phi}.

\section{Hankel products: special cases and known results}\label{sec:hankelspecial}

In this section we compare Section~\ref{sec:hankel} with known results and
discuss the Gaussian weight in several variables.

\subsection{One variable and the results of Yan and Zheng}

For $n=1$, $\sigma_m(F,G)\neq0$ by Lemma~\ref{lem:sigmanonzero}(2), so
Theorem~\ref{thm:hankel} is a complete characterisation: for non-holomorphic
$f,g$, $H_f^*H_g$ is bounded if and only if $D\le m$, compact if and only if
$D<m$, and in $S_p$ if and only if $p\big(1-\frac Dm\big)>1$. In particular
$H_f^*H_g\notin S_1$.

\begin{corollary}\label{cor:YZ}
Let $n=1$, $m=2$ and $f,g\in\mathcal{S}$. Then $H_f^*H_g$ is bounded on
$A^2(\mu_2)$ if and only if $f$ is holomorphic, or $g$ is holomorphic, or
$f=f_h+\kappa\bar z$ and $g=g_h+\lambda\bar z$ for some constants
$\kappa,\lambda$; in the last case $H_f^*H_g=\bar\kappa\lambda\,I$.
Consequently, $H_f^*H_g$ is compact, or belongs to some Schatten class, if and
only if $f$ or $g$ is holomorphic. In particular, $H_f$ is bounded if and only
if $f=f_h+\kappa\bar z$, and compact if and only if $f$ is holomorphic.
\end{corollary}

\begin{proof}
Assume that neither $f$ nor $g$ is holomorphic. Every monomial containing
$\bar z$ has degree at least $1$, so $D=\deg f_a+\deg g_a\ge2$, and the only
such monomial of degree $1$ is $\bar z$. By Theorem~\ref{thm:hankel} with
$n=1$, $m=2$, $H_f^*H_g$ is bounded if and only if $D=2$, that is,
$f_a=\kappa\bar z$ and $g_a=\lambda\bar z$; it is never compact, and never in
a Schatten class, since $D<2$ is impossible. In the bounded case
$\Phi(f,g)=\bar\kappa\lambda$, so $H_f^*H_g=\bar\kappa\lambda\,I$ by
Theorem~\ref{thm:hankelCn}. Alternatively, the corollary follows from
Theorem~\ref{thm:hankelCn} alone, since for $n=1$ the top-degree part
$\overline{\partial_{\bar z}F}\,\partial_{\bar z}G$ of $\Phi(f,g)$ does not
vanish. The statements about $H_f$ follow with $g=f$ and
Lemma~\ref{lem:hankelform}.
\end{proof}

\begin{remark}\label{rem:compareYZ}
Corollary~\ref{cor:YZ} is \cite[Theorem~1.2 and Corollaries~3.4, 3.5]{Yan2020}
for $\alpha=1$; for general $\alpha$ see Remark~\ref{rem:dilation} (then
$H_f^*H_g=\alpha^{-1}\bar\kappa\lambda\,I$ in the bounded case). For
anti-holomorphic symbols, its statements on boundedness and compactness are
also \cite[Theorems~19 and~20]{Ma2019}. Our route
differs from that of \cite{Yan2020} in the following respects.
\begin{enumerate}
\item For $m=2$ and $n=1$, Lemma~\ref{lem:deltaexact} gives the exact formula
\[
\delta_N(u,v)=\frac{(N+c)!}{\sqrt{N!\,(N+b+c-a-d)!}}\,
\big((N+c+1)_b-(N+c-d+1)_b\big)
\]
for $u=z^a\bar z^b$, $v=z^c\bar z^d$. If $bd>0$, Lemma~\ref{lem:deltaasymp}
gives $\delta_N\sim bd\,N^{\frac{a+b+c+d}{2}-1}$, whereas $\delta_N=0$ if
$bd=0$, since the two Pochhammer symbols are then equal. This agrees with
\cite[Lemma~3.1]{Yan2020} for $\alpha=1$ (there $f=z^m\bar z^n$,
$g=z^k\bar z^l$, and the constant is $nl$), and is obtained here without
Stirling's formula. For $u=v=\bar z$ we get $\delta_N=(N+1)-N=1$.
\item In \cite{Yan2020} the necessity is obtained from the extreme
quasi-homogeneous pieces of $f$ and $g$; here it follows from the leading
symbol $\sigma_m(F,G)$. For $m>2$ the extreme pieces do not suffice: for $m=4$
and $f=\bar z^2+z^2\bar z^3+z\bar z$, the products of the extreme pieces
$\bar z^2$ and $z\bar z$ are bounded, but $H_f$ is unbounded by
Corollary~\ref{cor:single}, since $\deg f_a=5>2$.
\end{enumerate}
\end{remark}

For $m>2$ there are non-trivial compact Hankel products. For instance, for
$m=4$ and $n=1$, $H_{\bar z}^*H_{z\bar z}$ is compact, and in $S_p$ if and only
if $p>4$, since $D=3<m$; $H_{\bar z}^*H_{z^2\bar z}$ is bounded but not compact,
since $D=4=m$; the operators $H_{z\bar z}$ and $H_{\bar z^2}$ are bounded but not
compact; and $H_{\bar z}\in S_p$ if and only if $p>4$.

\subsection{Anti-holomorphic symbols}

For anti-holomorphic symbols we compare our results with those of
Bommier-Hato and Youssfi \cite{Hato2007}.

\begin{remark}\label{rem:BHY}
\begin{enumerate}
\item For $f=\bar h$ with $h\in\mathcal{P}$ non-constant, $\deg f_a=\deg h$,
and Corollary~\ref{cor:single} is \cite[Theorems~A and~B]{Hato2007} for
polynomial $h$; for monomials $h=z^k$ these are \cite[Theorems~4.2
and~4.6]{Hato2007}.
\item For $f=\bar z^k$, the operator $H_f^*H_f$ is diagonal by
Lemma~\ref{lem:Hmonomial}, and Lemma~\ref{lem:deltaexact} gives its
eigenvalues $\delta_\alpha(\bar z^k,\bar z^k)$, cf.\
\cite[Proposition~2.6 and Lemma~3.3]{Hato2007}. The leading constant in
Lemma~\ref{lem:deltaasymp},
\[
\theta^k\,\Lambda_\theta(\bar z^k,\bar z^k)
=\theta^k\Big(\sum_{j=1}^n\frac{k_j^2}{\theta_j}+\Big(\frac2m-1\Big)|k|^2\Big),
\]
is the function $f_n(\theta)$ in the proof of \cite[Lemma~4.5]{Hato2007}.
\item For $m=2$, Corollary~\ref{cor:single} says that $H_f$ is bounded if and
only if $f_a=\sum_j\kappa_j\bar z_j$ for some constants $\kappa_j$, and compact
only if $f$ is holomorphic, in accordance with \cite[Theorem~A]{Hato2007}.
This also follows from Theorem~\ref{thm:hankelCn}: the top-degree part of
$\Phi(f,f)$ is $\sum_j|\partial_{\bar z_j}F|^2\neq0$, so $\Phi(f,f)$ is
constant if and only if $\deg f_a=1$.
\end{enumerate}
\end{remark}

\subsection{The Gaussian weight in several variables}

For $m=2$ and $n\ge2$ the leading symbol $\sigma_2(F,G)$ may vanish, and then
the conditions of Theorem~\ref{thm:hankel} are not necessary. Note that
$H_f^*H_g=0$ means that $H_f$ and $H_g$ have orthogonal ranges
(Lemma~\ref{lem:hankelform}).

\begin{example}\label{ex:Cn}
Let $m=2$ and $n=2$.
\begin{enumerate}
\item $f=\bar z_1$, $g=\bar z_2$: $\Phi(f,g)=0$, so $H_f^*H_g=0$ although
neither $f$ nor $g$ is holomorphic, whereas $H_{\bar z_1}^*H_{\bar z_1}=I$.
Indeed, $T_{z_1\bar z_2}=\partial_2M_{z_1}=M_{z_1}\partial_2=T_{z_1}T_{\bar z_2}$.
\item $f=z_2^k\bar z_1$, $g=\bar z_2$: again $H_f^*H_g=0$, although $D=k+2>m$
and $H_f$ is unbounded for $k\ge1$ by Corollary~\ref{cor:single}.
\item $f=z_1\bar z_2$, $g=z_2\bar z_1$: $H_f^*H_g=0$, although both $H_f$ and
$H_g$ are unbounded.
\end{enumerate}
In all three cases the anti-holomorphic variables of $f$ and $g$ are disjoint,
so $H_{fg}=0$ by Lemma~\ref{lem:deltaexact}. Thus, for $n\ge2$, the bounded
Hankel products $H_f^*H_g$ cannot be described in terms of $\deg f_a$ and
$\deg g_a$ alone.
\end{example}

\begin{proposition}\label{prop:disjoint}
Let $m=2$, $f,g\in\mathcal{S}$, and let $J_f$ (resp.\ $J_g$) be the set of
indices $j$ such that $\bar z_j$ occurs in $f_a$ (resp.\ $g_a$). If
$J_f\cap J_g=\emptyset$, then $\Phi(f,g)=0$, and hence $H_f^*H_g=0$.
\end{proposition}

\begin{proof}
If $\gamma\neq0$ and $\partial_{\bar z}^\gamma f\neq0$, then
$\supp\gamma\subset J_f$, because
$\partial_{\bar z}^\gamma f=\partial_{\bar z}^\gamma f_a$ for $\gamma\neq0$.
Similarly, $\partial_{\bar z}^\gamma g\neq0$ forces $\supp\gamma\subset J_g$.
Since $J_f\cap J_g=\emptyset$, every term of~\eqref{eq:Phi} vanishes.
\end{proof}

\begin{remark}\label{rem:ZCH}
Zhang, Cao and He \cite{Zhang2022} studied Toeplitz and Hankel products on the
Fock--Sobolev spaces $F^{2,k}$ of $\mathbb{C}^n$, normed by the weight
$|z|^{2k}e^{-|z|^2}dV(z)$, for symbols in the class of products
$\prod_{s=1}^np_s(z_s,\bar z_s)$ of polynomials in one variable each; for
$k=0$ this is $A^2(\mu_2)$. Their Theorem~1.2 states that $H_f^*H_g$ is
bounded if and only if $f$ or $g$ is holomorphic, or $n=1$ and
$f=f_1+a\bar z$, $g=g_1+b\bar z$ with holomorphic polynomials $f_1,g_1$ and
constants $a,b$; their Corollary~3.1 states that, for $n\ge2$, $H_f$ is
bounded only if $f$ is holomorphic. For $n\ge2$ and every $k\ge0$, the
necessity parts of both statements do not hold. Since the weight is radial,
\eqref{eq:norms} holds, up to a constant factor, with $A(s)$ replaced by
$\Gamma(s+k+n)$, and a direct computation shows that, for $n\ge2$,
$H_{\bar z_1}^*H_{\bar z_1}$ is diagonal with eigenvalues
\[
1+\frac{k\,(|\alpha|+n-1-\alpha_1)}{(|\alpha|+n)(|\alpha|+n-1)}
\in\Big[1,1+\frac kn\Big].
\]
Thus $H_{\bar z_1}$ is bounded, and $H_{\bar z_1}^*H_{\bar z_1}$ is bounded
but not compact; for $k=0$ it is the identity, in accordance with
Example~\ref{ex:Cn}(1) and \cite[Theorem~A]{Hato2007}. Moreover,
$H_{\bar z_1}^*H_{\bar z_2}$ vanishes for $k=0$ and is non-zero and compact
for $k>0$ (Section~\ref{sec:questions}).

The proof breaks down at two points. First, for $f=z^\beta\bar z^\gamma$ and
$g=z^\mu\bar z^\nu$, \cite[Lemma~3.1]{Zhang2022} states that the coefficient
$A_\alpha$ in $H_f^*H_ge_\alpha=A_\alpha e_{\alpha+\gamma+\mu-\beta-\nu}$
vanishes only if $\gamma=0$ or $\nu=0$, and that otherwise $A_\alpha$ is
asymptotic to $\big(\sum_j\gamma_j\nu_j/\alpha_j\big)
\alpha^{(\beta+\gamma+\mu+\nu)/2}$. For $f=\bar z_1$ and $g=\bar z_2$ the
first statement fails for $k=0$, and for $k>0$ the sum vanishes identically
while $A_\alpha\neq0$; the coefficient then comes from a lower-order term.
Second, in the proof of \cite[Lemma~3.2]{Zhang2022}, boundedness is reduced
to a condition that holds when, for every $s$, $f$ or $g$ does not contain
$\bar z_s$, and also, for $n\ge2$, when $f=a\bar z_s$ and $g=b\bar z_s$ for
the same $s$. The lemma admits the second case only for $n=1$, and it
identifies the first case with the case that $f$ or $g$ is holomorphic.
\end{remark}

\section{The symbol $\Phi$ and its analogue for general $m$}\label{sec:phi}

For $m=2$, Theorem~\ref{thm:hankelCn} reduces all questions about
$H_f^*H_g$ to the polynomial $\Phi(f,g)$. For general $m$ its role is played by
the composition formula of Proposition~\ref{prop:antiwick}, whose leading part
is $\sigma_m$. We discuss the pairs with $\sigma_m(F,G)\equiv0$, for which,
for $n\ge2$, the value of $m$ is unique, rational and at least $2$
(Proposition~\ref{prop:sigmavanish}).

\subsection{From $\Phi$ to $\sigma_m$}\label{sec:phisigma}

For $m=2$ the part of degree $D-2$ of $\Phi(f,g)$ is
$\sigma_2(F,G)=\sum_j\overline{\partial_{\bar z_j}F}\,\partial_{\bar z_j}G$;
when it vanishes, lower-order terms decide, and Theorem~\ref{thm:hankelCn}
does this bookkeeping at all orders at once. For general $m$, since
$\log\tau_1(\ell)-\log\tau_2(\ell)=\Delta_{P,Q}(\mathfrak a-\mathfrak b)(\ell-Q)
=\big(\frac2m-1\big)\frac{PQ}{\ell}+O(\ell^{-2})$, the terms with $|\gamma|=1$
in~\eqref{eq:commutator} and the radial part produce the two terms
of~\eqref{eq:sigma}. Writing $\partial_{\bar z}F=\frac{\bar EF}{|z|^2}\,z+\bar\partial_\perp F$
with $\bar\partial_\perp F$ orthogonal to $z$, and $\bar\partial_rF=\bar EF/|z|$,
one obtains
\[
\sigma_m(F,G)=\langle\bar\partial_\perp F,\bar\partial_\perp G\rangle
+\frac2m\,\overline{\bar\partial_rF}\,\bar\partial_rG,\qquad
\langle X,Y\rangle=\sum_j\overline{X_j}Y_j ,
\]
the inner product of the $\bar\partial$-gradients with the radial component
weighted by $\frac2m$. For $m=2$ it vanishes when the gradients are
orthogonal, for instance for disjoint anti-holomorphic variables
(Proposition~\ref{prop:disjoint}). For $m\neq2$ orthogonality is not enough:
$\sigma_m(F,G)\equiv0$ requires
$\langle\bar\partial_\perp F,\bar\partial_\perp G\rangle
=-\frac2m\overline{\bar\partial_rF}\,\bar\partial_rG$, which by
Proposition~\ref{prop:sigmavanish} needs powers of $|z|^2$ in $F$ or $G$. For
instance, $H_{\bar z_1}^*H_{\bar z_2}$ vanishes for $m=2$, but for $m\neq2$ it
is bounded if and only if $m>2$, in which case it is compact, and it is in
$S_p$ if and only if $p(1-\frac2m)>n$ (Theorem~\ref{thm:radmono} with $j=1$).

\subsection{Integration by parts}\label{sec:ibp}

For $m=2$ we have $T_{\bar z_j}=\partial_j$ (Lemma~\ref{lem:antiwick}). For
general $m$ the role of $\bar z_j$ is played by $|z|^{m-2}\bar z_j$; as in
Section~\ref{sec:radial}, continuous symbols of polynomial growth are allowed.

\begin{lemma}\label{lem:ibp}
Let $m\ge2$, $j\in\{1,\dots,n\}$, $h\in\mathcal{P}$, and
$f(z)=|z|^{m-2}\bar z_j\,h(z)$. Then $T_f=\frac2m\,\partial_jM_h$ on
$\mathcal{P}$, and for $g\in\mathcal{S}$ and $\varphi,\psi\in\mathcal{P}$,
\[
\langle H_g\varphi,H_f\psi\rangle=\frac2m\,
\langle T_{\partial_{\bar z_j}g}\varphi,h\psi\rangle .
\]
In particular,
$H_f^*H_g=\frac2m\,T_{\bar h}\,T_{\partial_{\bar z_j}g}$ on $\mathcal{P}$.
\end{lemma}

\begin{proof}
Since $\partial_{\bar z_j}e^{-|z|^m}=-\frac m2|z|^{m-2}z_j\,e^{-|z|^m}$ and
$\partial_{\bar z_j}\overline{h\psi}=\overline{\partial_j(h\psi)}$, integration
by parts gives, for every $X\in\mathcal{S}$ and $\psi\in\mathcal{P}$,
\[
\langle X,f\psi\rangle
=-\frac2m\int_{\mathbb{C}^n}X\,\overline{h\psi}\;
\partial_{\bar z_j}e^{-|z|^m}\,dV
=\frac2m\Big(\langle\partial_{\bar z_j}X,h\psi\rangle
+\langle X,\partial_j(h\psi)\rangle\Big);
\]
there are no boundary terms, since $X\overline{h\psi}$ has polynomial growth.
For $X\in\mathcal{P}$ the first term vanishes, which gives
$P(f\psi)=\frac2m\,\partial_j(h\psi)$. For $X=H_g\varphi=g\varphi-P(g\varphi)$
the second term vanishes, because $X\perp A^2(\mu_m)$, and
$\partial_{\bar z_j}X=(\partial_{\bar z_j}g)\,\varphi$. Since
$\langle H_g\varphi,H_f\psi\rangle=\langle H_g\varphi,f\psi\rangle$, the
identity follows. The last statement follows from Lemma~\ref{lem:hankelform}
(see Section~\ref{sec:radial}),
since $\langle T_u\varphi,h\psi\rangle=\langle T_{\bar h}T_u\varphi,\psi\rangle$.
\end{proof}

For $m=2$ and $f=\bar z_jh$, Lemma~\ref{lem:ibp} is the special case
$\Phi(f,g)=\bar h\,\partial_{\bar z_j}g$ of Theorem~\ref{thm:hankelCn}. For
monomials $h$, the first statement is also Lemma~\ref{lem:radial} with
$r=\frac m2-1$ and $q=\mathbf 1_j$, for which $\tau=\frac2m$.

\begin{corollary}\label{cor:evenm}
Let $n\ge2$, let $m\ge4$ be even, and let $f=|z|^{m-2}\bar z_1$, so that
$f\in\mathcal{S}$ and $\deg f_a=m-1$. Then $H_f^*H_{\bar z_1}=\frac2m\,I$,
and $H_f^*H_g=0$ for every $g\in\mathcal{S}$ that does not depend on
$\bar z_1$. For example, $H_f^*H_{\bar z_2^k}=0$ for all $k\ge1$, although
$D=m-1+k$. Consequently, for $n\ge2$ the conditions in
Theorem~\ref{thm:hankel}(1)--(3) are not necessary for any even $m$.
\end{corollary}

\begin{proof}
Apply Lemma~\ref{lem:ibp} with $j=1$ and $h=1$. For $m=2$ the last statement
is Example~\ref{ex:Cn}(2).
\end{proof}

For $F=|z|^{m-2}\bar z_1$ and $G=\bar z_2^k$ in
Proposition~\ref{prop:sigmavanish} we have $\hat p=\frac m2$, $r=\frac m2-1$,
$\hat q=k$ and $t=0$, so that $\frac2m\,\hat p\hat q=(\hat p-r)(\hat q-t)$ and $\sigma_m(F,G)\equiv0$. Thus
Corollary~\ref{cor:evenm} gives pairs with vanishing leading symbol for which
the cancellation is exact at all orders.

\subsection{Monomials multiplied by powers of $|z|^2$}\label{sec:radmonosec}

If the anti-holomorphic variables of two monomials are disjoint, the Gaussian
part of~\eqref{eq:commutator} vanishes, and the composition formula can be
evaluated exactly.
This decides all questions for monomials multiplied by powers of $|z|^2$,
including the case $\sigma_m\equiv0$.

\begin{theorem}\label{thm:radmono}
Let $m>0$ and $n\ge1$, let $r,t\ge0$ be real and $a,b,c,d\in\mathbb{N}_0^n$
with $b\cdot d=0$, and let $f=|z|^{2r}z^a\bar z^b$ and
$g=|z|^{2t}z^c\bar z^d$, where $b\neq0$ or $r>0$, and $d\neq0$ or $t>0$. Put
$\nu=\frac2m$, $\hat p=|b|+r$, $\hat q=|d|+t$ and $D=2r+2t+|a|+|b|+|c|+|d|$, and define
$j\in\{1,2,3,\infty\}$ as follows:
\begin{enumerate}
\item $j=1$ if $\nu\hat p\hat q\neq|b|\,|d|$;
\item $j=2$ if $\nu\hat p\hat q=|b|\,|d|$ and $m\neq2(1+r+t)$;
\item $j=3$ if $\nu\hat p\hat q=|b|\,|d|$, $m=2(1+r+t)>2$, $|b|\ge2$ and $|d|\ge2$;
\item $j=\infty$ in the remaining case, that is, if $\nu\hat p\hat q=|b|\,|d|$,
$m=2(1+r+t)$, and $m=2$ or $|b|=1$ or $|d|=1$.
\end{enumerate}
If $j=\infty$, then $H_f^*H_g=0$. If $j<\infty$, then $H_f^*H_g$ is bounded on
$A^2(\mu_m)$ if and only if $D\le jm$, compact if and only if $D<jm$, and in
$S_p$, $p>0$, if and only if $p\big(j-\frac Dm\big)>n$.
\end{theorem}

\begin{proof}
Let $|\alpha|=\ell$, $x=\ell+|c|-|d|$, $X=x+n$ and $s=b+c-a-d$. By
Lemma~\ref{lem:radial}, $T_{\bar fg}=\partial^{a+d}M_{z^{b+c}}\,\lambda_1(E)$,
$T_{\bar f}=\partial^aM_{z^b}\,\tau_{\bar f}(E)$ and
$T_g=\partial^dM_{z^c}\,\tau_g(E)$. Since $b\cdot d=0$, $M_{z^b}$ and
$\partial^d$ commute, and $\partial^dM_{z^c}$ maps $\mathcal{P}_\ell$ into
$\mathcal{P}_x$; hence
\begin{equation}\label{eq:radmonofactor}
H_f^*H_g=\partial^{a+d}M_{z^{b+c}}\,(\lambda_1-\lambda_2)(E),\qquad
\lambda_2(\ell)=\tau_{\bar f}(x)\,\tau_g(\ell),
\end{equation}
with $\lambda_2(\ell)=0$ if $x<0$, which is~\eqref{eq:commutator} without the
Gaussian part.
If $\alpha+s\notin\mathbb{N}_0^n$, then $T_{\bar fg}$ and $T_{\bar f}T_g$
both vanish on $e_\alpha$ by Lemma~\ref{lem:radial}. Otherwise
$\alpha+c\ge d$, since $b_i=0$ whenever $d_i>0$. Thus the intermediate index
$\alpha+c-d$ lies in $\mathbb{N}_0^n$, so that $x\ge0$, and
$|\alpha+s|=x+|b|-|a|\ge0$; hence $\lambda_1(\ell)$, $\tau_{\bar f}(x)$ and
$\tau_g(\ell)$ are given by the Gamma ratios of Lemma~\ref{lem:radial}, and
the formulas below apply.
With $\mathfrak a=\log A$
and $\mathfrak b=\log B$, a direct computation gives
$\lambda_1(\ell)=e^{\Delta(x)}\lambda_2(\ell)$, where
\begin{equation}\label{eq:radmonoDelta}
\Delta(x)=\Delta_{\hat p,\hat q}\mathfrak a(x)-\Delta_{|b|,|d|}\mathfrak b(x);
\end{equation}
for $r=t=0$ this is $\varepsilon_\alpha$ of Lemma~\ref{lem:deltaexact}.
By~\eqref{eq:norms},
$H_f^*H_ge_\alpha=c_s(\alpha)\,e_{\alpha+s}$ with
$c_s(\alpha)=\big(e^{\Delta(x)}-1\big)\,\Omega(\alpha)$, where
$\Omega(\alpha)=\lambda_2(\ell)\big(\rho(\ell+\sum_is_i)/\rho(\ell)\big)^{1/2}\Pi(\alpha)$
and $\Pi(\alpha)^2=\frac{(\alpha+b+c)!}{\alpha!}\,
\frac{(\alpha+b+c)!}{(\alpha+s)!}$ is a product of $|a|+|b|+|c|+|d|$ factors
$\alpha_i+k$ with fixed integers $k$. By~\eqref{eq:gammaratio}, there are
$C,c>0$ such that, for large $\ell$, $0\le\Omega(\alpha)\le C\ell^{D/m}$ for
all $\alpha$, and $\Omega(\alpha)\ge c\,\ell^{D/m}$ on
$\mathcal{C}=\{\alpha:\alpha_i\ge\frac\ell{2n}\text{ for all }i\}$, which contains
at least $c'\ell^{\,n-1}$ multi-indices with $|\alpha|=\ell$.

By \cite[5.11.8]{DLMF}, which holds for every fixed $h\in\mathbb{C}$,
$\log\Gamma(y+h)$ has
an asymptotic expansion in powers of $y^{-1}$ with the coefficients
$\frac{(-1)^kB_k(h)}{k(k-1)}$, $k\ge2$, where $B_k$ are the Bernoulli
polynomials. In~\eqref{eq:radmonoDelta} the
logarithmic terms cancel, and $\Delta(x)\sim\sum_{k=1}^{\infty}\eta_kX^{-k}$ with
\[
\eta_k=\frac{(-1)^{k+1}}{k(k+1)}\Big(\nu^{-k}\mathcal{D}_{k+1}(\nu\hat p,\nu\hat q)
-\mathcal{D}_{k+1}(|b|,|d|)\Big),
\]
where $\mathcal{D}_k(u,w)=B_k(u+w)-B_k(u)-B_k(w)+B_k(0)$. A direct computation with
$B_2$, $B_3$ and $B_4$ gives $\eta_1=\nu\hat p\hat q-|b|\,|d|$; if $\eta_1=0$, then
$\eta_2=-\frac12|b|\,|d|\,\big(1+r+t-\frac m2\big)$; and if
$\eta_1=\eta_2=0$, then $\hat p\hat q=(1+r+t)|b|\,|d|$ and
$\eta_3=-\frac16|b|\,|d|\,(|b|-1)(|d|-1)(r+t)$. Hence $\eta_j\neq0$ in the
cases (1)--(3).

In case (4), $\Delta\equiv0$. Indeed, if $m=2$, then $r=t=0$ and $\mathfrak a=\mathfrak b$.
Let $|b|=1$; the case $|d|=1$ is symmetric. Then $\hat p\hat q=(1+r+t)|d|$ gives
$t(1+r-|d|)=0$, so that $\nu\hat p=1$ and $\hat q=|d|$, or $\nu\hat q=1$ and
$\hat p=|d|$. By the functional equation, $e^{\Delta_{\hat p,\hat q}\mathfrak a(x)}$
equals $\frac{X+\hat q}X$ if $\nu\hat p=1$ and $\frac{X+\hat p}X$ if
$\nu\hat q=1$, and
$e^{\Delta_{1,|d|}\mathfrak b(x)}=\frac{X+|d|}X$; thus $\Delta\equiv0$, and
$c_s(\alpha)=0$ for all $\alpha$.

If $j<\infty$, then $e^{\Delta(x)}-1\sim\eta_jX^{-j}$, so that, for large
$\ell$, $|c_s(\alpha)|\le C\ell^{D/m-j}$ for all $\alpha$ and
$|c_s(\alpha)|\ge c\,\ell^{D/m-j}$ on $\mathcal{C}$. Since
$\alpha\mapsto\alpha+s$ is injective, $H_f^*H_g$ is a weighted shift,
so, as in the proof of Lemma~\ref{lem:bands}(2), it is bounded if and only if
$c_s(\alpha)$ is bounded, that is, $D\le jm$, and compact if and only if
$c_s(\alpha)\to0$ as $|\alpha|\to\infty$, that is, $D<jm$. In the compact
case its singular values are the numbers $|c_s(\alpha)|$, as in the proof of
Lemma~\ref{lem:schattenbands}, so $H_f^*H_g\in S_p$ if and only if
$\sum_\alpha|c_s(\alpha)|^p<\infty$, that is, $p\big(j-\frac Dm\big)>n$. If
$D\ge jm$, then $H_f^*H_g$ is not compact and lies in no $S_p$, in accordance
with $p\big(j-\frac Dm\big)\le0<n$.
\end{proof}

For $n\ge2$ and integers $r,t$, the symbols $f$ and $g$ are homogeneous with
$f=f_a$ and $g=g_a$, so that $F=f$ and $G=g$ in Section~\ref{sec:leading}, and
Proposition~\ref{prop:sigmavanish}, applied with $F_1'=z^a\bar z^b$ and
$G_1'=z^c\bar z^d$, shows that $\sigma_m(f,g)\equiv0$ if and only if
$b\cdot d=0$ and $\nu\hat p\hat q=|b|\,|d|$, that is, $j\ge2$; if
$b\cdot d\neq0$, Theorem~\ref{thm:hankel} applies. Thus, for these pairs, the
conditions of Theorem~\ref{thm:hankel}, with $D$ replaced by $D-(j-1)m$, are
necessary and sufficient, and the products vanish exactly when the two Gamma ratios
in~\eqref{eq:radmonoDelta} reduce to the same rational function of $X$.

For the symbols $(|z|^{m-2}\bar z_1)^k$, \eqref{eq:radmonofactor} can be
written with the operators
\begin{equation}\label{eq:fracint}
\mathcal{J}_\mu\varphi(z)=\frac1{\Gamma(\mu)}\int_0^1(1-\xi)^{\mu-1}\,
\xi^{\nu n-1}\,\varphi(\xi^\nu z)\,d\xi,\qquad \mu>0,\ \nu=\frac2m,
\end{equation}
that is, the value at $1$ of the Riemann--Liouville fractional integral of
order $\mu$ of $\xi\mapsto\xi^{\nu n-1}\varphi(\xi^\nu z)$, see
\cite[Section~B.3, (B.3.2)]{Andrews1999}. By the Beta integral
\cite[5.12.1]{DLMF},
\begin{equation}\label{eq:fracintE}
\mathcal{J}_\mu\varphi=\frac{\Gamma(y)}{\Gamma(y+\mu)}\,\varphi,\qquad
y=\nu(\ell+n),\quad\varphi\in\mathcal{P}_\ell .
\end{equation}
Recall the Pochhammer symbol $(y)_k$ from Section~\ref{sec:monomial}.

\begin{corollary}\label{cor:family}
Let $n\ge2$, $m\ge2$, let $k\ge1$ be an integer, and let
$f=\big(|z|^{m-2}\bar z_1\big)^k=|z|^{k(m-2)}\bar z_1^k$ and $g=\bar z_2$. Put
$\nu=\frac2m$. Then, on $\mathcal{P}$,
\begin{equation}\label{eq:family}
H_f^*H_g=\nu\,M_{z_1^k}\partial_2\,Q_k\big(\nu(E+n)\big)\,\mathcal{J}_{1+\nu(k-1)},
\end{equation}
where $Q_k(y)=(y)_k-(y+1-\nu)_{k-1}\,\big(y+\nu(k-1)\big)$ is a polynomial of
degree at most $k-2$. In particular:
\begin{enumerate}
\item if $k=1$ or $m=2$, then $H_f^*H_g=0$;
\item if $k=2$ and $m>2$, then
$H_f^*H_g=-\nu^2(1-\nu)\,M_{z_1^2}\partial_2\,\mathcal{J}_{1+\nu}$ is a non-zero
compact operator, and $H_f^*H_g\in S_p$ if and only if $p>mn$;
\item if $k\ge3$ and $m>2$, then $H_f^*H_g$ is unbounded.
\end{enumerate}
\end{corollary}

\begin{proof}
Here $b=k\mathbf 1_1$, $d=\mathbf 1_2$, $r=\frac k2(m-2)$ and $t=0$ in
Theorem~\ref{thm:radmono}, so that $\nu\hat p\hat q=k=|b|\,|d|$ and $D=k(m-1)+1$. With
$y=\nu(\ell+n)$ and $\nu(k+r)=k$, the functional equation turns the factors in
\eqref{eq:radmonofactor}, given by Lemma~\ref{lem:radial}, into
\begin{align*}
\lambda_1(\ell)&=\frac{\nu\,(y)_k\,\Gamma(y)}{\Gamma(y+1+\nu(k-1))},\\
\lambda_2(\ell)&=\frac{\nu\,(y+1-\nu)_{k-1}\,\big(y+\nu(k-1)\big)\,\Gamma(y)}
{\Gamma(y+1+\nu(k-1))},
\end{align*}
and~\eqref{eq:family} follows from~\eqref{eq:fracintE}. The two products in
$Q_k$ are monic of degree $k$, and their zeros have the same sum, so
$\deg Q_k\le k-2$; moreover $Q_2=-\nu(1-\nu)$. Since $m=2(1+r)$ if and only if
$(k-1)(m-2)=0$, Theorem~\ref{thm:radmono} gives $j=\infty$ if $k=1$ or $m=2$,
and $j=2$ otherwise. For $k=2$ we have $D=2m-1<2m$ and
$p\big(2-\frac Dm\big)=\frac pm$; for $k\ge3$ and $m>2$, $D\ge3m-2>2m$.
\end{proof}

For $k=2$ and every integer $m\ge3$, $f\in\mathcal{S}$, $\sigma_m(f,g)\equiv0$,
and $H_f^*H_g$ is compact although $D=2m-1>m$. With Example~\ref{ex:Cn}, the
conditions in Theorem~\ref{thm:hankel}(1)--(3) are thus not necessary for
any integer $m\ge2$ when $n\ge2$.

\begin{example}\label{ex:radmono}
Let $n\ge2$.
\begin{enumerate}
\item $m=3$, $f=|z|^2\bar z_1^2$, $g=\bar z_2$ (Corollary~\ref{cor:family}
with $k=2$): $D=5>m$, but $H_f^*H_g$ is compact:
$\max_{|\alpha|=N}|c_s(\alpha)|$ is of order $N^{-1/3}$, and so is
$|c_s(\alpha)|$ along every direction $\alpha/|\alpha|\in\Sigma_n^+$, whereas
$c_s(\alpha)=0$ for $\alpha_2=0$; for $n=2$,
$N^{1/3}\max_{|\alpha|=N}|c_s(\alpha)|$ tends to
$\frac2{9\sqrt3}\big(\frac23\big)^{2/3}\approx0.0979$; for $0<m<5$, $m\neq3$,
it is unbounded by Theorem~\ref{thm:hankel}.
\item $m=3$, $f=|z|^2\bar z_1^2$, $g=z_1\bar z_2$: $j=2$ and $D=6=2m$, so
$H_f^*H_g$ is bounded and not compact; for $n=2$ the maximal coefficients tend
to approximately $0.0722$.
\item $m=6$, $f=|z|^2\bar z_1$, $g=|z|^2\bar z_2^2$: $\nu\hat p\hat q=2=|b|\,|d|$ and
$m=2(1+r+t)$, so $H_f^*H_g=0$, also after multiplying $f$ and $g$ by
holomorphic monomials; this does not follow from Lemma~\ref{lem:ibp}.
\item $m=18$, $f=|z|^8\bar z_1^2$, $g=|z|^8\bar z_2^2$: $j=3$, with
$\eta_3=-\frac{16}3$; $D=20>m$, but $H_f^*H_g$ is compact, and in $S_p$ if
and only if $p>\frac{9n}{17}$.
\end{enumerate}
\end{example}

\subsection{Open questions}\label{sec:questions}

For $m=2$, a complete description of the pairs $(f,g)$ for which $\Phi(f,g)$
is constant remains open: $\Phi(f,g)=0$ for disjoint anti-holomorphic
variables (Proposition~\ref{prop:disjoint}), but $f=g=\bar z_1$ gives
$\Phi(f,g)=1$.
For $m\neq2$, Theorems~\ref{thm:hankel}
and~\ref{thm:radmono} leave the following case open.

\begin{question}\label{q:products}
Let $n\ge2$ and let $m>2$ be rational. Characterise the bounded, compact and
Schatten class Hankel products $H_f^*H_g$ for the pairs $(f,g)$ with
$\sigma_m(F,G)\equiv0$ that are not covered by Theorem~\ref{thm:radmono}. Is
there a symbol calculus for the composition formula of
Proposition~\ref{prop:antiwick} that extends Theorem~\ref{thm:hankelCn}?
\end{question}

Two effects have to be controlled: the Gaussian parts
in~\eqref{eq:commutator} of different pairs of monomials may cancel each other
or the radial parts, and lower-degree parts of $f_a$ and $g_a$ contribute at the
order $|\alpha|^{\frac{D-1}m-1}$, which for $m>1$ exceeds the order
$|\alpha|^{\frac Dm-2}$ in Theorem~\ref{thm:radmono}. For $m=2$,
Theorem~\ref{thm:hankelCn} handles all orders at once.
Corollary~\ref{cor:family} suggests that fractional integrals in the radial
variable may play the role that the differential operators of
Lemma~\ref{lem:antiwick} play for $m=2$.

Finally, our methods apply to other radial weights. For $k>0$ let
\[
d\mu_{m,k}(z)=|z|^{2k}e^{-|z|^m}\,dV(z),
\]
so that $A^2(\mu_{2,k})$ is the Fock--Sobolev space $F^{2,k}$ of
Remark~\ref{rem:ZCH}. Since $\mu_{m,k}$ is radial, Lemma~\ref{lem:BHY}
applies, and~\eqref{eq:norms} holds, up to a constant factor, with $A(s)$
replaced by $A(s+k)$ (compare the proof of Lemma~\ref{lem:radial}). This shift does not affect the asymptotics in
Lemma~\ref{lem:Wasymp} or the estimates for $(\mathfrak a-\mathfrak b)''$ in
the proofs of Lemmas~\ref{lem:upper} and~\ref{lem:deltaasymp}, and we expect
the proofs of Theorems~\ref{thm:toeplitz} and~\ref{thm:hankel} to carry over
to $A^2(\mu_{m,k})$. For $m=2$, however, $\rho(s)=\Gamma(s+k+n)/\Gamma(s+n)$ is
not constant, the radial part in~\eqref{eq:commutator} does not vanish, and
Theorem~\ref{thm:hankelCn} does not carry over. For instance, for $n\ge2$ the
commutator $H_{\bar z_1}^*H_{\bar z_2}=[S_2^*,S_1]$ has no Gaussian part, and
its radial part gives, on $F^{2,k}$,
\[
H_{\bar z_1}^*H_{\bar z_2}\,z^\alpha
=-\frac{k\,\alpha_2}{(|\alpha|+n)(|\alpha|+n-1)}\,z^{\alpha+\mathbf 1_1-\mathbf 1_2}.
\]
Thus $H_{\bar z_1}^*H_{\bar z_2}$ is non-zero and compact, and it is in $S_p$
if and only if $p>n$, whereas it vanishes for $k=0$ (Example~\ref{ex:Cn}(1)).
More generally, let $a,b\ge1$. The product $H_{\bar z_1^a}^*H_{\bar z_2^b}$
vanishes for $k=0$ (Proposition~\ref{prop:disjoint}), and a similar
computation shows that, in the normalised monomials $e_\alpha$ of $F^{2,k}$,
\[
H_{\bar z_1^a}^*H_{\bar z_2^b}\,e_\alpha=c_\alpha\,
e_{\alpha+a\mathbf 1_1-b\mathbf 1_2},\qquad
c_\alpha=-\frac{k\,ab\,(\alpha_1^a\alpha_2^b)^{1/2}}{|\alpha|^2}\,\big(1+o(1)\big)
\]
as $\min\{\alpha_1,\alpha_2\}\to\infty$, and
$|c_\alpha|\le C(|\alpha|+1)^{(a+b)/2-2}$ for all $\alpha$. Hence, for $k>0$,
$H_{\bar z_1^a}^*H_{\bar z_2^b}$ is bounded if and only if $a+b\le4$, compact
if and only if $a+b<4$, and in $S_p$ if and only if $p>2n/(4-a-b)$. Thus, for
$k>0$, products whose symbols have disjoint anti-holomorphic variables need
not vanish, and whether they are bounded depends on the degrees.

\begin{question}\label{q:focksobolev}
Let $n\ge2$ and $k>0$. Characterise the bounded, compact and Schatten class
Hankel products $H_f^*H_g$, $f,g\in\mathcal{S}$, on the Fock--Sobolev space
$F^{2,k}$ for the pairs $(f,g)$ with $\sigma_2(F,G)\equiv0$. Is there an
analogue of Theorem~\ref{main:hankelCn}? More generally, the same question can
be asked on $A^2(\mu_{m,k})$ for rational $m>2$, cf.\ Question~\ref{q:products}.
\end{question}

\section*{Declaration of generative AI and AI-assisted technologies in the
manuscript preparation process}

During the preparation of this work the author used Claude (Anthropic) to
check proofs and computations and to improve the wording and presentation.
After using this tool, the author reviewed and edited the content as needed
and takes full responsibility for the content of the publication.

\providecommand{\bysame}{\leavevmode\hbox to3em{\hrulefill}\thinspace}
\providecommand{\MR}{\relax\ifhmode\unskip\space\fi MR }
\providecommand{\MRhref}[2]{%
  \href{http://www.ams.org/mathscinet-getitem?mr=#1}{#2}
}
\providecommand{\href}[2]{#2}

\end{document}